\documentclass[11pt]{amsart}

\usepackage[margin=1in]{geometry}
\usepackage{amsmath,amssymb,amsfonts,amsthm}
\usepackage{mathrsfs}
\usepackage{enumitem}
\usepackage{array,booktabs,multirow}
\usepackage{tikz}
\usetikzlibrary{arrows.meta,calc,intersections,decorations.pathmorphing}

\usepackage{kotex}
\usepackage{tikz-cd}
\usepackage[colorlinks=true,linkcolor=blue,citecolor=blue,urlcolor=blue]{hyperref}
\usepackage{comment}

\theoremstyle{plain}
\newtheorem{theorem}{Theorem}[section]
\newtheorem{proposition}[theorem]{Proposition}
\newtheorem{lemma}[theorem]{Lemma}
\newtheorem{corollary}[theorem]{Corollary}

\theoremstyle{definition}
\newtheorem{definition}[theorem]{Definition}
\newtheorem{example}[theorem]{Example}

\theoremstyle{remark}
\newtheorem{remark}[theorem]{Remark}

\title[Parity of fake quadrics isogenous to a product of mixed type]{Parity of fake quadrics\\ isogenous to a product of mixed type}

\author{Do Geun Kim}
\address{Department of Mathematics, POSTECH, 77 Cheongam-ro, Nam-gu, Pohang, Gyeongbuk, 37673, Korea}
\email{rlaehrms@postech.ac.kr}

\date{\today}

\begin{document}

\begin{abstract}
A fake quadric $S$ is a smooth minimal compact complex surface of general type with the same numerical invariants as the smooth quadric $\mathbb{P}^1\times\mathbb{P}^1$, namely $p_g(S)=q(S)=0$ and $K_S^2=8$. Fake quadrics whose universal cover is the product $\mathbb{H}\times\mathbb{H}$ of two upper half-planes are divided into reducible and irreducible ones, according to whether their fundamental groups are reducible or irreducible lattices in $\operatorname{Aut}(\mathbb{H}\times\mathbb{H})$. The reducible ones are precisely the fake quadrics isogenous to a product of curves (cf.~\cite{C00}). They are further divided into two types: the unmixed type and the mixed type. In \cite{CCCK25}, the authors posed the problem of determining the parity of the intersection forms of fake quadrics and showed that five of the twelve families of unmixed type consist of even fake quadrics. Subsequently, in \cite{CF26}, it was shown that the family corresponding to $D_4\times\mathbb{Z}/2$ also consists of even fake quadrics. The parity of the intersection forms of all twelve families of unmixed type was determined in \cite{CKKL26}, where it was shown that exactly three families consist of odd fake quadrics. In this paper, we treat the remaining case of mixed type and prove that all five families of this type consist of even fake quadrics. Together with the results of \cite{CCCK25, CF26, CKKL26} this completes the determination of the parity of the intersection forms of all reducible fake quadrics: fourteen of the seventeen families consist of even fake quadrics, while the remaining three consist of odd fake quadrics.
\end{abstract}

\maketitle

\tableofcontents

\section{Introduction}\label{section1}

In this paper, we study the parity of the intersection forms of fake quadrics. We begin by recalling the definition of a fake quadric and the notion of parity of its intersection form.

\begin{definition}
A fake quadric is a smooth minimal compact complex surface $S$
of general type with $p_g(S)=q(S)=0$ and $K_S^2=8$.
\end{definition}

Let $S$ be a fake quadric. Its Severi lattice $\mathrm{Num}(S)$,
the group of divisor classes modulo numerical equivalence
endowed with the intersection pairing, has rank two and is
naturally isomorphic to
\[
H^2(S,\mathbb{Z})/\mathrm{Tors}(S),
\]
where $\mathrm{Tors}(S)$ denotes the torsion subgroup of
$H^2(S,\mathbb{Z})$.
By Poincar\'e duality, the intersection form on $\mathrm{Num}(S)$
is unimodular.

\begin{definition}
A fake quadric $S$ is called an even (resp.~odd)
fake quadric if the intersection form on $\mathrm{Num}(S)$
is even (resp.~odd).
\end{definition}

\medskip

One of the fundamental results in this direction is due to M. H. Freedman. In \cite{F82}, he showed that the homeomorphism type of a closed, oriented, simply connected topological $4$-manifold $M$ is completely determined by its intersection form $Q_M$ together with the Kirby--Siebenmann invariant. For a complex surface, the Kirby--Siebenmann invariant automatically vanishes. Hence, the homeomorphism type of a simply connected compact complex surface is completely determined by its intersection form. 

\medskip

The intersection form is a unimodular integral symmetric bilinear form. If it is indefinite, its isomorphism class is uniquely determined by its
rank, signature, and parity (see \cite{S73}).

\medskip

Let $S$ be a minimal algebraic surface of general type with $p_g(S)=0$. Then $q(S)=0$ (see \cite[Theorem~X.4]{B96}). By the Bogomolov--Miyaoka--Yau inequality, we have $1\leq K_S^2\leq9$. By Noether's formula and the Hirzebruch signature theorem (see \cite{BHPV04,H66}), we have
\[
b_2(S)=10-K_S^2,\qquad \tau(S)=K_S^2-8.
\]
Consequently, the rank and signature of the intersection form depend only on $K_S^2$.

\medskip

If $K_S^2=9$, the intersection form is positive definite and unimodular of rank one, and hence is isomorphic to $\langle 1\rangle$. In particular, it is necessarily odd. If $1\leq K_S^2\leq 8$, the intersection form is indefinite, and its isomorphism class is completely determined by $K_S^2$ and its parity. 

\medskip

Suppose now that the intersection form $Q_S$ is even. Recall that the signature of an even unimodular lattice is divisible by $8$ (see \cite{S73}). Since $\tau(S)=K_S^2-8$, for a surface of general type with $1\leq K_S^2\leq 9$, the only possible value satisfying $K_S^2-8\equiv 0\pmod{8}$ is 
\[
K_S^2=8.
\] 
Thus, if $K_S^2\neq 8$, the intersection form of a minimal surface of general type with $p_g=0$ must be odd. These observations provide a natural motivation for determining the parity of the intersection forms of fake quadrics. Although Freedman's classification theorem does not apply to fake quadrics isogenous to a higher product, since they are not simply connected, the parity of their intersection forms provides a natural topological distinction among them.

\medskip

The classification of fake quadrics remains an open problem. Fake quadrics whose universal cover is biholomorphic to the product of two upper half-planes can be divided into two classes, namely, the reducible and irreducible cases. The reducible case corresponds precisely to fake quadrics isogenous to a higher product. The classification of fake quadrics isogenous to a higher product yields seventeen families, twelve of unmixed type and five of mixed type
(see \cite{BCG08, C00, F13}).

\medskip

\begin{definition}[{\cite[Section~3]{C00},\cite[Section~2]{FL22}}]
A surface $S$ is said to be isogenous to a higher product if $S\cong (C_1\times C_2)/G$, where $C_i$ is a smooth compact curve with $g(C_i)\geq 2$ and $G$ is a finite subgroup of $\operatorname{Aut}(C_1\times C_2)$ acting freely on $C_1\times C_2$. Let $H:=G\cap\bigl(\operatorname{Aut}(C_1)\times\operatorname{Aut}(C_2)\bigr)$ be the subgroup of $G$ consisting of the elements preserving the two factors. We distinguish two types:

\noindent
(1) \emph{Unmixed type}: if $H=G$, so that $G$ acts diagonally on $C_1\times C_2$.

\noindent
(2) \emph{Mixed type}: if $H\neq G$, so that some elements of $G$ exchange the two factors. In this case, $C_1\cong C_2=:C$, and $H$ is a normal subgroup of index two in $G$.

In the mixed action, fix an element $t\in G\setminus H$ and set $\tau:=t^2\in H$. Let $\varphi\in\operatorname{Aut}(H)$ be the automorphism defined by $\varphi(h):=tht^{-1}$. Then, the action of $G$ on $X:=C\times C$ takes the following form:
\[
\begin{aligned}
h(x,y)&=(hx,\varphi(h)y),\\
t(x,y)&=(y,\tau x),
\end{aligned}
\qquad \text{for all }h\in H.
\]
\end{definition}

\medskip

Let us recall the following problems posed in \cite{CCCK25}.

\medskip

\noindent\textbf{Problem 1} (\cite{CCCK25}). Does there exist an odd fake quadric?\\
(1) Determine which fake quadrics are even.\\ 
(2) Determine which fake quadrics are odd.

\medskip

In \cite{CCCK25, CF26, CKKL26}, the authors gave partial answers to these problems by studying fake quadrics isogenous to a higher product of unmixed type. More precisely, in \cite{CCCK25}, where these problems were originally posed, the authors showed that five of the twelve families of unmixed type consist of even fake quadrics. Subsequently, in \cite{CF26}, it was shown that the family corresponding to $D_4\times\mathbb{Z}/2$ also consists of even fake quadrics. In \cite{CKKL26}, the authors completely determined the parity of the intersection forms of the remaining families of unmixed type, showing in particular that exactly three families consist of odd fake quadrics.

\medskip

Our main result is the determination of the parity of the intersection forms of the remaining five families, thereby answering Problem~1, posed in \cite{CCCK25}, for fake quadrics isogenous to a higher product of mixed type.

\begin{theorem}\label{main}
All five families of fake quadrics isogenous to a
higher product of mixed type consist of even fake
quadrics.
\end{theorem}

In the table below, we summarize the group-theoretic data and the parity of the intersection forms of these five families. The group-theoretic data are taken from \cite{FL22}. Here $T$ denotes the branching data in the signature $(0;T)$ of the quotient map $C\to C/H\cong\mathbb P^1$. We write $D_{p,q,r}:=\langle x,y\mid x^p=y^q=1,\ xyx^{-1}=y^r\rangle$, and denote by $G(n,k)$ the $k$-th group of order $n$ in the GAP Small Groups Library.

\begin{table}[h!]
\centering
\resizebox{\textwidth}{!}{%
\begin{tabular}{c|c|c|c|c|c|c|c}
$G$ & $\mathrm{Id}(G)$ & $H$ & $\mathrm{Id}(H)$& $g(C)$ & $T$ & $H_1(S,\mathbb{Z})$ & parity \\
\hline

$D_{2,8,5}\rtimes(\mathbb{Z}/2)^2$& $G(64,92)$& $(\mathbb{Z}/2)^2\times D_4$& $G(32,46)$& 9& $[2,2,2,2,2]$& $(\mathbb{Z}/2)^3\times\mathbb{Z}/8$& EVEN \\

$G(256,3678)$& $G(256,3678)$& $((\mathbb{Z}/2)^3\rtimes\mathbb{Z}/4) \rtimes\mathbb{Z}/4$& $G(128,36)$& 17& $[4,4,4]$& $(\mathbb{Z}/2)^2\times(\mathbb{Z}/4)^2$& EVEN \\

$G(256,3678)$& $G(256,3678)$& $((\mathbb{Z}/2)^3\rtimes\mathbb{Z}/4)\rtimes\mathbb{Z}/4$& $G(128,36)$& 17& $[4,4,4]$& $(\mathbb{Z}/2)^4\times\mathbb{Z}/4$& EVEN \\

$G(256,3678)$& $G(256,3678)$& $((\mathbb{Z}/2)^3\rtimes\mathbb{Z}/4)\rtimes\mathbb{Z}/4$& $G(128,36)$& 17& $[4,4,4]$& $(\mathbb{Z}/4)^3$& EVEN \\

$G(256,3679)$& $G(256,3679)$& $((\mathbb{Z}/2)^3\rtimes\mathbb{Z}/4)\rtimes\mathbb{Z}/4$& $G(128,36)$& 17& $[4,4,4]$& $(\mathbb{Z}/2)^2\times(\mathbb{Z}/4)^2$& EVEN \\

\end{tabular}%
}
\end{table}

We now explain the main ideas behind our approach. 

\medskip

In \cite{CKKL26}, the authors determined the parity of the intersection forms in the unmixed case by studying the obstructions to $G$-linearization of $G$-invariant line bundles. They considered the following exact sequence for each curve $C_i$ ($i=1,2$):
\[
0 \longrightarrow\operatorname{Hom}(G,\mathbb{C}^*) \longrightarrow\operatorname{Pic}(G;C_i) \longrightarrow\operatorname{Pic}(C_i)^G \longrightarrow H^2(G,\mathbb{C}^*) \longrightarrow 0.
\]
Since the natural projections from $C_1\times C_2$ onto the two factors are $G$-equivariant, the external tensor product of two $G$-invariant line bundles on $C_1$ and $C_2$ is again $G$-invariant. By choosing suitable line bundles on the two curves, the authors were able to cancel their obstructions to $G$-linearization by taking the external tensor product. The resulting $G$-linearized line bundles descend to $S=(C_1\times C_2)/G$ and were used to determine the parity of the intersection forms.

\medskip

Let us now turn to the mixed case. The geometry of fake quadrics of mixed type was studied in detail in \cite{FL22}, where the authors used orbit divisors to construct effective divisors on these surfaces. However, the sublattice of $\operatorname{Num}(S)$ generated by these orbit divisors may have a large index, and constructing orbit divisors that generate a sublattice of smaller index is not straightforward. We therefore adopt a different approach to determine the parity of the intersection forms.

\bigskip

In the mixed case, the two factors of the product are isomorphic to the same curve $C$. This observation suggests considering the external tensor product $\theta_C\boxtimes\theta_C$ of a suitable theta characteristic $\theta_C$ on $C$. Our approach is based on the following lemma.

\begin{lemma}[{\cite[Lemma~2.6]{CCCK25}}]\label{K_s 2-div}
Let $S$ be a fake quadric. Then the intersection form is even if and only if $K_S$ is divisible by $2$ in $\operatorname{Num}(S)$.
\end{lemma}

Indeed, suppose that there exists an $H$-invariant theta characteristic $\theta_C$ on $C$ such that the external tensor product $\theta_C\boxtimes\theta_C$ admits a $G$-linearization. Let $\pi : X:=C\times C\to S$ be the quotient map. It descends to a line bundle $M$ on $S$. Since
\[
\pi^*(M^{\otimes2})\cong K_X\cong\pi^*K_S,
\]
the line bundle $M^{\otimes2}\otimes K_S^{-1}$ is torsion. Consequently,
\[
2[M]=[K_S]\quad\text{in }\operatorname{Num}(S).
\]
Hence, $K_S$ is divisible by $2$ in $\operatorname{Num}(S)$, and hence the intersection form is even by Lemma~\ref{K_s 2-div}. 

\medskip

Thus, in order to show that the intersection form is even, it suffices to establish the existence of an $H$-invariant theta characteristic $\theta_C$ on $C$ such that $\theta_C\boxtimes\theta_C$ admits a $G$-linearization.

\bigskip

The paper is organized as follows. In Section~\ref{section2}, we recall several notions and results from group cohomology that will be used throughout the paper. In Section~\ref{section3}, we prove that the intersection form is even in the case $G=G(64,92)$. In Section~\ref{section4}, we treat the remaining four families, corresponding to $G=G(256,3678)$ or $G(256,3679)$, and show that their intersection forms are all even. The group-theoretic computations needed to establish the injectivity of the restriction map in Section~4 are presented in Appendix~\ref{sigma}.

\bigskip
\noindent{\bf Notation}\\
Throughout this paper, we work over $\mathbb{C}$. For a smooth projective curve $C$ and a surface $S$ on which a finite group $G$ acts, we use the following notation.

\smallskip

\noindent $T=[m_1,\ldots,m_r]$: the branching data of the quotient map $\pi:C\to C/G$. The signature of this covering is $(g(C/G);m_1,\ldots,m_r)$.

\smallskip

\noindent $\Gamma:=\pi_1^{\mathrm{orb}}\bigl(C/G\setminus\{p_1,\cdots,p_r\} ,(m_1,\ldots,m_r)\bigr)$: the orbifold fundamental group associated with\\ $(g(C/G); m_1,\ldots,m_r)$, where $p_1,\ldots,p_r$ are the branch points. $\Gamma$ fits in the exact sequence $$1\longrightarrow \pi_1(C) \longrightarrow \Gamma \xrightarrow{\ \psi\ }G \longrightarrow 1$$ and admits the presentation
(cf. \cite[Definition~5.5, Proposition~5.8, Example~5.10]{C08})
\[
\Gamma=\left\langle\alpha_1,\beta_1,\ldots,\alpha_g,\beta_g,\gamma_1,\ldots,\gamma_r \mid\prod_{j=1}^{g}[\alpha_j,\beta_j]\,\gamma_1\cdots\gamma_r=1,\,\,\gamma_i^{m_i}=1,\,\, 1\leq i\leq r \right\rangle.
\]
If $g=g(C/G)=0$, this reduces to $\Gamma=\left\langle\gamma_1,\ldots,\gamma_r \mid \gamma_1\cdots\gamma_r=1,\;\gamma_i^{m_i}=1,\,\,1\leq i\leq r \right\rangle.$

\smallskip

\noindent $\operatorname{Num}(S)$: the group of divisor classes modulo numerical equivalence.

\noindent $\operatorname{Pic}(C)$: the group of isomorphism classes of line bundles on $C$.

\noindent $\operatorname{Pic}(C)^G$: the group of isomorphism classes of $G$-invariant line bundles on $C$.

\noindent $\operatorname{Pic}(G;C)$: the group of $G$-linearized line bundles on $C$.

\noindent $\delta_G^C\colon\operatorname{Pic}(C)^G\to H^2(G,\mathbb{C}^*)$: the obstruction map for $G$-linearization.

\noindent $L_1\boxtimes L_2$: the external tensor product on $C_1\times C_2$  of line bundles $L_i$ on $C_i$.

\noindent $G(n,k)$: the $k$-th group of order $n$ in GAP Small Groups Library.

\noindent $[x,y]$: the commutator of $x$ and $y$, defined by $[x,y]=xyx^{-1}y^{-1}$.

\noindent $\operatorname{res}^G_H$: the restriction homomorphism in group cohomology for a subgroup $H$ in $G$.

\noindent $\operatorname{cor}^G_H$: the corestriction homomorphism in group cohomology for a subgroup $H$ in $G$.

\noindent $\operatorname{inf}_{G/H}^G$: the inflation homomorphism in group cohomology for a normal subgroup $H$ in $G$.

\bigskip

\noindent\textbf{Acknowledgements.}\\
The author is deeply grateful to his advisor, Kyoung-Seog Lee, for suggesting the initial approach to the problem, for encouraging him to pursue the mixed type cases, and for his guidance, support, and many valuable mathematical discussions throughout this work. The author is also grateful to Fabrizio Catanese and JongHae Keum for helpful discussions and encouragement during the preparation of the paper \emph{Odd and even fake quadrics isogenous to a product}. The author is partially supported by the National Research Foundation (NRF) of Korea grant funded by the Korea government (MSIT) (RS-2024-00394189), the POSCO Science Fellowship of POSCO TJ Park Foundation and the Basic Research Laboratory Program of NRF (RS-2026-25508638). 

\bigskip

\noindent\textbf{AI disclosure.}\\
The author independently developed the overall strategy for solving the problem and the specific computational methods needed to implement it. The author first applied these methods to determine the parity of the intersection form in the case $G=G(64,92)$. In applying the same strategy to the remaining cases, certain group-theoretic results were required. At this stage, the author used OpenAI's ChatGPT (GPT-5.6 Sol) in developing the proof of Lemma~\ref{iso} and identifying suitable defining relations for computing the conjugation action of $\sigma$ in Appendix~\ref{sigma}. ChatGPT was also used for minor English editing and stylistic improvements. All resulting mathematical arguments and computations were independently verified by the author.

\bigskip
\section{Preliminaries on group cohomology}\label{section2}

In this section, we recall some basic facts about group cohomology that will be used in the subsequent computations. In particular, we study the behavior of the corestriction map under conjugation, describe cohomology classes in $H^2(H,\mathbb{Z}/2)$ in terms of central extensions, and give a criterion for the injectivity of the restriction map. For further details on group cohomology, we refer to \cite[Chapter~6]{W94}.

\medskip

We first recall three natural maps in group cohomology associated with subgroups and quotient groups.

\begin{definition}[Restriction]
Let $H$ be a subgroup of $G$ and let $A$ be a $G$-module. The inclusion $H\hookrightarrow G$ induces a natural map
\[
\operatorname{res}_H^G: H^n(G,A)\longrightarrow H^n(H,A),
\]
called the restriction map.
\end{definition}

\medskip

For a $G$-module $A$ and a subgroup $H$ of $G$, we denote by
\[
A^H:=\{a\in A\mid h\cdot a=a
\text{ for all }h\in H\}
\]
the subgroup of $H$-invariant elements of $A$.

\begin{definition}[Corestriction]
Let $H$ be a subgroup of finite index in $G$ and let $A$ be a $G$-module. The norm map
\[
A^H\longrightarrow A^G,\qquad a\longmapsto\sum_{gH\in G/H}g\cdot a
\]
induces a morphism
\[
\operatorname{cor}_H^G: H^n(H,A)\longrightarrow H^n(G,A),
\]
called the corestriction map.
\end{definition}

\begin{definition}[Inflation]
Let $H$ be a normal subgroup of $G$ and let $A$ be a $G$-module. Then $A^H$ is naturally a $G/H$-module via the action $(gH)\cdot a=g\cdot a$. The quotient map $G\to G/H$ and the inclusion $A^H\hookrightarrow A$ induce the composite
\[
\operatorname{inf}_{G/H}^G: H^n(G/H,A^H)\longrightarrow H^n(G,A^H) \longrightarrow H^n(G,A),
\]
called the inflation map.
\end{definition}

In the following example and discussion, we assume that $A$ is a trivial $G$-module. In particular, $A^H=A$.

\begin{example}
If $b:G\times G\to A$ is a $2$-cocycle on $G$, then
\[
\operatorname{res}_H^G([b])=[b|_{H\times H}].
\]
Similarly, if $H$ is normal in $G$ and $\pi:G\to G/H$ is the quotient map and $c$ is a $2$-cocycle on $G/H$ with coefficients in $A$, then
\[
\operatorname{inf}_{G/H}^G([c])=[c\circ(\pi\times\pi)].
\]
\end{example}

For fixed trivial coefficients $A$, group cohomology $H^n(-,A)$ is a contravariant functor from the category of groups to the category of abelian groups. We will use this functoriality, together with the naturality of the corestriction map, to study the behavior of restriction, corestriction, and inflation under automorphisms
\[
1\longrightarrow H\longrightarrow G \longrightarrow G/H\longrightarrow 1,
\]
where $H$ is a normal subgroup of finite index in $G$.

\medskip

Let $\Phi:G\to G$ be an automorphism preserving $H$, and let $\varphi=\Phi|_H$ and $\overline\Phi:G/H\to G/H$ be the induced automorphisms of $H$ and $G/H$, respectively. By the functoriality of group cohomology and the naturality of the corestriction map, we have we have
\begin{align*}
\varphi^*\circ\operatorname{res}_H^G &=\operatorname{res}_H^G\circ\Phi^*,\\
\Phi^*\circ\operatorname{cor}_H^G &=\operatorname{cor}_H^G\circ\varphi^*,\\
\Phi^*\circ\operatorname{inf}_{G/H}^G &=\operatorname{inf}_{G/H}^G\circ\overline\Phi^*.
\end{align*}

In our setting, we are particularly interested in
automorphisms of $H$ induced by conjugation by elements
of $G\setminus H$. The following lemma shows that the
corestriction map is invariant under such automorphisms.

\begin{lemma}\label{act trivially}
Let $H$ be a normal subgroup of finite index in $G$. Let $t\in G\setminus H$ and let $\varphi\in\operatorname{Aut}(H)$ be defined by $\varphi(h)=tht^{-1}$. Then $\operatorname{cor}_H^G\circ\varphi^*=\operatorname{cor}_H^G$ on $H^2(H,\mathbb{C}^*)$.
\end{lemma}

\begin{proof}
Consider the inner automorphism
\[
\Phi:G\longrightarrow G,\qquad g\longmapsto tgt^{-1}.
\]
Since $H\triangleleft G$, we have $\Phi|_H=\varphi$.
Moreover, inner automorphisms act trivially on group
cohomology with trivial coefficients
(see \cite[Theorem~6.7.8]{W94}).
Thus, by naturality of the corestriction map, we obtain
\[
\operatorname{cor}_H^G\circ\varphi^*
=\Phi^*\circ\operatorname{cor}_H^G
=\operatorname{cor}_H^G.
\]
\end{proof}

\bigskip

We next describe cohomology classes in $H^2(H,\mathbb{Z}/2)$ in terms of central extensions. This description will allow us to compute the restriction of a cohomology class to a subgroup of order two by examining the square of a lift of its generator. Throughout this discussion, we regard $A=\mathbb{Z}/2$ as a trivial $H$-module and write it additively.

\begin{definition}
A map $b:H\times H\to \mathbb{Z}/2$ is called a $2$-cocycle if
\[
b(g,h)+b(gh,k)=b(h,k)+b(g,hk),\quad \text{for all $g,h,k\in H$.}
\]
It is called normalized if $b(1,h)=b(h,1)=0$ for every $h\in H$.
\end{definition}

\medskip

Every class in $H^2(H,\mathbb{Z}/2)$ admits a normalized $2$-cocycle representative. Indeed, the cocycle identity gives $b(1,h)=b(h,1)=b(1,1)$ for every $h\in H$. Taking the constant $1$-cochain $a(h)=b(1,1)$, we obtain a normalized representative $b-\delta a$ of the same cohomology class, where $(\delta a)(g,h)=a(h)-a(gh)+a(g)$.

\medskip

A normalized $2$-cocycle determines a central extension of $H$ by $\mathbb{Z}/2$ as follows:

\begin{proposition}\label{central-extension}
Let $b : H\times H\to\mathbb{Z}/2$ be a normalized $2$-cocycle. Then the multiplication $(g,\epsilon)(h,\eta) =(gh,\epsilon+\eta+b(g,h))$ defines a group structure on $\widetilde H_b:=H\times\mathbb{Z}/2$. The element $z:=(1,1)$ is central of order two, and the projection onto the first factor gives a central extension
\[
1 \longrightarrow\langle z\rangle \longrightarrow\widetilde H_b \xrightarrow{\operatorname{pr}_1}H \longrightarrow 1.
\]
\end{proposition}

\begin{proof}
Associativity follows from the cocycle identity. Since $b$ is normalized, $(1,0)$ is the identity, and the inverse of $(g,\epsilon)$ is given by
\[
(g,\epsilon)^{-1} =(g^{-1},\epsilon+b(g,g^{-1})),
\]
where $b(g,g^{-1})=b(g^{-1},g)$ follows from the cocycle identity. Moreover,
\[
z^2=(1,0),\qquad z(h,\eta)=(h,1+\eta)=(h,\eta)z.
\]
Thus $z$ is central of order two. Finally, $\operatorname{pr}_1$ is a surjective group homomorphism with kernel $\langle z\rangle$.
\end{proof}

\begin{remark}
Conversely, every central extension of $H$ by $\mathbb{Z}/2$ is equivalent to one obtained from a normalized $2$-cocycle, since $H^2(H,\mathbb{Z}/2)$ classifies such extensions up to equivalence (see \cite[Theorem~6.6.3]{W94}).
\end{remark}

\medskip

We now explain how to compute the values $b(h,h)$ of a normalized $2$-cocycle $b$, where $h$ is an element of order two. This will be used in the computations in Section~\ref{section3}.

\medskip

Let $\xi=[b]\in H^2(H,\mathbb{Z}/2)$, where $b$ is a normalized $2$-cocycle, and let $h\in H$ be an element of order two. By the multiplication in $\widetilde H_b$, any lift $\widetilde h=(h,\epsilon)$ of $h$ satisfies
\begin{equation}\label{lift}
\widetilde h^{\,2}=(1,2\epsilon+b(h,h))=(1,b(h,h))=z^{b(h,h)}.
\end{equation}
In particular, the square is independent of the choice of the lift.

\medskip

Recall that the restriction of $\xi$ to $\langle h\rangle$ vanishes if and only if the corresponding restricted central extension splits (see \cite[Lemma~2.14]{CKKL26}). Since this extension splits if and only if $\widetilde h^{\,2}=1$, under the identification $H^2(\langle h\rangle,\mathbb{Z}/2)\cong\mathbb{Z}/2$, we obtain
\[
\operatorname{res}_{\langle h\rangle}^H(\xi)=b(h,h).
\]
In particular, $b(h,h)$ depends only on the cohomology class $\xi$, not on the choice of its normalized representative. Moreover, for any $\varphi\in\operatorname{Aut}(H)$, the pullback cocycle $\varphi^*b$, defined by
\[
(\varphi^*b)(g,h)=b(\varphi(g),\varphi(h)),
\]
is normalized and represents $\varphi^*\xi$. Consequently, $b+\varphi^*b$ is a normalized $2$-cocycle representing $\xi+\varphi^*\xi$, and
\[
(b+\varphi^*b)(h,h)=b(h,h)+b(\varphi(h),\varphi(h)).
\]
Hence these values can be computed by examining the squares of lifts of $h$ and $\varphi(h)$ in the same central extension.

\bigskip

We now turn to the groups under consideration. The Schur multipliers of these groups can be found in the LMFDB \cite[\href{https://www.lmfdb.org/Groups/Abstract}{Abstract Groups}]{LMFDB26}. 

\begin{table}[htbp]
\centering
\begin{tabular}{c|c|c|c}
\hline
$G$ & $H$ & $H^2(G,\mathbb{C}^*)$ & $H^2(H,\mathbb{C}^*)$\\
\hline
$G(64,92)$ & $G(32,46)$ & $(\mathbb{Z}/2)^3$ & $(\mathbb{Z}/2)^6$\\
$G(256,3678)$ & $G(128,36)$ & $(\mathbb{Z}/2)^3$ & $(\mathbb{Z}/2)^4$\\
$G(256,3679)$ & $G(128,36)$ & $(\mathbb{Z}/2)^3$ & $(\mathbb{Z}/2)^4$\\
\hline
\end{tabular}
\caption{The Schur multipliers of $G$ and $H$
with trivial coefficients in $\mathbb{C}^*$.}
\label{table}
\end{table}

\medskip

In the cases $G=G(256,3678)$ and $G=G(256,3679)$, the computation of the obstruction to $G$-linearization can be simplified by establishing the injectivity of the restriction map
\[
\operatorname{res}_H^G: H^2(G,\mathbb{C}^*) \longrightarrow H^2(H,\mathbb{C}^*).
\]
Indeed, if this map is injective, it suffices to show that the restriction of the obstruction class to $H$ vanishes. To this end, we use the Lyndon--Hochschild--Serre spectral sequence.

\begin{theorem}[Lyndon--Hochschild--Serre spectral sequence {\cite{HS53}}]
Let $H$ be a normal subgroup of a group $G$, set $Q:=G/H$, and let $M$ be a $G$-module. Then there is a convergent first-quadrant spectral sequence
\[
E_2^{p,q}=H^p(Q,H^q(H,M)) \Longrightarrow H^{p+q}(G,M),
\]
where $H^q(H,M)$ is equipped with its natural $Q$-module structure.
\end{theorem}

\medskip

For our purposes, we use the following seven-term exact sequence arising from the Lyndon--Hochschild--Serre spectral sequence.

\medskip

\begin{proposition}[Seven-term exact sequence
{\cite{DHW12, Sah74}}]\label{seven term}
Let $H$ be a normal subgroup of a group $G$, set $Q:=G/H$, and let $M$ be a $G$-module. Then there is an exact sequence
\[
\begin{aligned}
0&\longrightarrow H^1(Q,M^H) \longrightarrow H^1(G,M) \longrightarrow H^1(H,M)^Q\\
&\longrightarrow H^2(Q,M^H) \longrightarrow H^2(G,M)_1\\
&\longrightarrow H^1(Q,H^1(H,M)) \longrightarrow H^3(Q,M^H),
\end{aligned}
\]
where
\[
H^2(G,M)_1:= \ker\left( \operatorname{res}_H^G: H^2(G,M)\longrightarrow H^2(H,M) \right).
\]
\end{proposition}

\medskip

In our setting, $Q\cong\mathbb{Z}/2$ and $M=\mathbb{C}^*$ with the trivial $G$-action. The preceding proposition gives the following criterion for the injectivity of the restriction map.

\medskip

\begin{corollary}\label{restriction-injectivity}
Let $H$ be a normal subgroup of index two in $G$, and set $Q:=G/H$ and $\widehat H:=\operatorname{Hom}(H,\mathbb{C}^*)$. If $H^1(Q,\widehat H)=0$, then the restriction map
\[
\operatorname{res}_H^G: H^2(G,\mathbb{C}^*) \longrightarrow H^2(H,\mathbb{C}^*)
\]
is injective.
\end{corollary}

\begin{proof}
Since $\mathbb{C}^*$ is a trivial $G$-module, we have
\[
H^1(H,\mathbb{C}^*)=\operatorname{Hom}(H,\mathbb{C}^*)=\widehat H.
\]
Moreover, since $Q\cong\mathbb{Z}/2$, we have $H^2(Q,\mathbb{C}^*)=0.$ By Proposition~\ref{seven term}, there is an exact sequence
\[
0\longrightarrow H^2(G,\mathbb{C}^*)_1\longrightarrow H^1(Q,\widehat H).
\]
Therefore, the vanishing of $H^1(Q,\widehat H)$ implies that $H^2(G,\mathbb{C}^*)_1=0$. Consequently, $\operatorname{res}_H^G$ is injective.
\end{proof}

\bigskip
\section{The case $G=G(64,92)$}\label{section3}

In this section, we consider the case $G=G(64,92)$ and $H=G(32,46)$. Let $C$ be a smooth projective curve of genus $9$ equipped with an $H$-action such that the quotient map $\pi:C\longrightarrow C/H\cong\mathbb{P}^1$ is a ramified covering of signature $(0;[2,2,2,2,2])$.

\medskip

We first carry out some group-theoretic computations that will be used later.

\medskip

Following \cite[1.13]{FP15App}, we choose a generating vector $(k_1,\ldots,k_5)$ of $H$ and a mixed element $t\in G\setminus H$
as follows:
\[
\begin{aligned}
k_1={}&(1,\,5)(2,\,7)(3,\,11)(6,\,9)(8,\,14)(15,\,16),\\
k_2={}&(2,\,7)(4,\,12)(6,\,9)(8,\,14)(10,\,13)(15,\,16),\\
k_3={}&(1,\,13)(2,\,8)(3,\,12)(4,\,11)
       (5,\,10)(6,\,14)(7,\,15)(9,\,16),\\
k_4={}&(1,\,4)(2,\,14)(3,\,10)(5,\,12)
       (6,\,8)(7,\,16)(9,\,15)(11,\,13),\\
k_5={}&(1,\,3)(2,\,6)(4,\,10)(5,\,11)
       (7,\,9)(8,\,14)(12,\,13)(15,\,16).
\end{aligned}
\]
\[
t=(1,\,2,\,4,\,8,\,5,\,9,\,12,\,16)(3,\,7,\,10,\,15,\,11,\,6,\,13,\,14).
\]
Here all permutations are regarded as elements of the symmetric group $\mathfrak{S}_{16}$ and are composed from right to left.

\medskip

Set $r:=k_1k_3$, $s:=k_1$, $e_1:=k_3k_4$, $e_2:=k_5$. By direct computation, these elements satisfy the relations
\[
r^4=s^2=e_1^2=e_2^2=1,\quad srs=r^{-1},\quad [e_1,e_2]=1,\quad [r,e_i]=[s,e_i]=1\quad (i=1,2).
\]
Together with the fact that $r,s,e_1,e_2$ generate $H$ (see (2) below), these relations yield a surjective homomorphism $D_4\times(\mathbb Z/2)^2\longrightarrow H$. Since both groups have order $32$, this homomorphism is an isomorphism. Further direct computations give the following lemma.

\begin{lemma}
With the notation above, the following hold.
\begin{enumerate}
\item[(1)]
$H=\langle r,s\rangle\times\langle e_1,e_2\rangle\cong D_4\times(\mathbb Z/2)^2$.
\item[(2)]
The generating vector is given by
\[
(k_1,k_2,k_3,k_4,k_5)=(s,se_1e_2,sr,sre_1,e_2).
\]
\item[(3)]
The automorphism $\varphi$ of $H$ induced by conjugation by the mixed element $t$ is given by
\[
\varphi(r)=r,\quad \varphi(s)=se_2,\quad \varphi(e_1)=e_1,\quad \varphi(e_2)=r^2e_2.
\]
Moreover, $t^2=re_1$.
\end{enumerate}
\end{lemma}

\medskip

We now return to our geometric setting.

\medskip

Let $p_1,\ldots,p_5\in\mathbb P^1$ be the branch points of $\pi$ corresponding to $k_1,\ldots,k_5$, respectively, and let
\[
E_i:=\bigl(\pi^{-1}(p_i)\bigr)_{\mathrm{red}},
\quad i=1,\ldots,5,
\]
be the corresponding reduced fibers.

\begin{lemma}\label{K_C}
$K_C\cong\mathcal{O}_C(E_5)$.
\end{lemma}

\begin{proof}
The branch generator $k_5=e_2$ is central in $H$, whereas $k_1,k_2,k_3,k_4$ are noncentral involutions. Hence the fixed-point divisor of $k_5$ is exactly $E_5$, and $\operatorname{deg} E_5=\frac{|H|}{2}=16$. Consider the quotient morphism $f:C\longrightarrow B_0:=C/\langle k_5\rangle$. It is a degree-two morphism whose ramification divisor is $E_5$. By the Riemann--Hurwitz formula for $f$, 
\[
2g(C)-2=2(2g(B_0)-2)+16.
\]
Since $g(C)=9$, we obtain $g(B_0)=1$. The Hurwitz formula for $f$ is $K_C\cong f^*K_{B_0}\otimes\mathcal{O}_C(E_5)$. Since $K_{B_0}\cong\mathcal{O}_{B_0}$, this reduces to $K_C\cong\mathcal{O}_C(E_5)$.
\end{proof}

Consider the generalized quaternion group
\[
Q_{16}=\langle R,S\mid R^8=1,\ S^2=R^4,\ SRS^{-1}=R^{-1}\rangle, \quad z=R^4.
\]
The element $z$ is central of order two, and
\[
1
\longrightarrow \langle z\rangle
\longrightarrow Q_{16}\xrightarrow{q}D_4
\longrightarrow 1,
\quad q(R)=r,\ q(S)=s,
\]
is a central extension. Pulling back the central extension along the projection $p\colon H\longrightarrow D_4$, we obtain the following commutative diagram of central extensions:
\[
\begin{tikzcd}
1 \arrow[r] & \mathbb Z/2 \arrow[r] \arrow[d,"\cong"] & \widetilde H \arrow[r,"\widetilde q"]  \arrow[d,"\operatorname{pr}_2"] & H \arrow[r] \arrow[d,"p"] & 1 \\
1 \arrow[r] & \langle z\rangle \arrow[r] & Q_{16} \arrow[r,"q"] & D_4 \arrow[r] & 1.
\end{tikzcd}
\]
Here $\widetilde H:=H\times_{D_4}Q_{16}=\{(h,u)\in H\times Q_{16}\mid p(h)=q(u)\}$, and $\widetilde q=\operatorname{pr}_1$.

Let $\xi_0\in H^2(D_4,\mathbb Z/2)$ be the above extension class of $D_{4}$. Then the extension class of $\widetilde H$ is $\xi:=p^*(\xi_0)\in H^2(H,\mathbb Z/2)$. The coefficient inclusion $\mathbb Z/2\cong\{\pm1\}\hookrightarrow\mathbb C^*$ induces a homomorphism $\iota\colon H^2(H,\mathbb Z/2)\longrightarrow H^2(H,\mathbb C^*)$. We set $x:=\iota(\xi)$. In particular, $2x=0$.

\medskip

Let $b_\xi\in Z^2(H,\mathbb Z/2)$ be a normalized $2$-cocycle representing $\xi$. The pullback cocycle $b_{\varphi^*\xi}:=\varphi^*b_\xi$ represents $\varphi^*\xi$ and is given by $b_{\varphi^*\xi}(g,h)=b_\xi(\varphi(g),\varphi(h))$. The projections of the branch generators are
\[
\bigl(p(k_1),\ldots,p(k_5)\bigr)=(s,s,sr,sr,1).
\]
Using the defining relations for $\varphi$, we also obtain
\[
\bigl(p(\varphi(k_1)),\ldots,p(\varphi(k_5))\bigr)=(s,r^2s,sr,sr,r^2).
\]

To compute the cocycle values, we examine the squares of lifts
of these elements in $Q_{16}$.
By the defining relations of $Q_{16}$, we have
\[
(R^2)^2=R^4=z,\quad (SR^k)^2=z,\quad \text{for every}\quad k\in\mathbb{Z}.
\]
Thus, every lift of a reflection in $D_4$ and every lift of $r^2$ has square $z$, whereas every lift of the identity has square $1$.

\medskip

Applying the formula for the square of a lift in \eqref{lift}, we obtain the following table:
\[
\begin{array}{c|c|c|c|c}
i & p(k_i) & p(\varphi(k_i))
& b_\xi(k_i,k_i)
& b_{\varphi^*\xi}(k_i,k_i)\\
\hline
1 & s   & s    & 1 & 1\\
2 & s   & r^2s & 1 & 1\\
3 & sr  & sr   & 1 & 1\\
4 & sr  & sr   & 1 & 1\\
5 & 1   & r^2  & 0 & 1
\end{array}
\]

Define $\beta:=\xi+\varphi^*\xi\in H^2(H,\mathbb Z/2)$, $y:=\iota(\beta)=x+\varphi^*x$. Then the normalized $2$-cocycle $b_\beta:=b_\xi+b_{\varphi^*\xi}$ represents $\beta$. In particular, $b_\beta(k_i,k_i)=b_\xi(k_i,k_i)+b_{\varphi^*\xi}(k_i,k_i)$. By the above table, we obtain
\[
\bigl(b_\beta(k_i,k_i)\bigr)_{i=1}^{5}=(0,0,0,0,1).
\]
Thus the restriction of $\beta$ to $\langle k_i\rangle$ is trivial for $i=1,\ldots,4$ and nontrivial for $i=5$.

\medskip

We now construct an invariant theta characteristic with obstruction $y$. Recall the following result:
\begin{proposition}[{\cite[Proposition~2.2]{D99}}, {\cite[Remark~7.2]{D03}}]\label{prop:dolgachev_exact}
Let $G$ be a finite group and let $X$ be a smooth projective variety with $G$-action. Then we have the following exact sequence of abelian groups
\begin{equation}\label{eq:exact}
0 \longrightarrow \operatorname{Hom}(G,\mathbb{C}^*)
\longrightarrow \operatorname{Pic}(G;X)
\longrightarrow \operatorname{Pic}(X)^{G}
\xrightarrow{\delta_G^X} H^{2}(G,\mathbb{C}^*).
\end{equation}
Moreover, the map $\delta_G^X : \operatorname{Pic}(X)^G \longrightarrow H^{2}(G,\mathbb{C}^*)$ is surjective when $X$ is a smooth projective curve with genus $g\geq 2$.
\end{proposition}

By Proposition~\ref{prop:dolgachev_exact}, there exists $L\in\operatorname{Pic}(C)^H$ such that $\delta_H^C(L)=y$.

\medskip

Recall that $\beta\in H^2(H,\mathbb{Z}/2)$ is represented by the normalized $2$-cocycle $b_\beta$ and that $y=\iota(\beta)$. Thus the normalized $2$-cocycle
\[
c_\beta:H\times H\longrightarrow\mathbb{C}^*,
\qquad
c_\beta(g,h):=(-1)^{b_\beta(g,h)},
\]
represents $y=\delta_H^C(L)$.

Since $L$ is $H$-invariant, we may choose line bundle automorphisms $\alpha_h:L\to L$ covering the action of $h\in H$. As the corresponding obstruction class is represented by $c_\beta$, we may rescale these automorphisms so that
\[
\alpha_g\circ\alpha_h =c_\beta(g,h)\alpha_{gh}
\]
for all $g,h\in H$, with $\alpha_1=\operatorname{id}_L$. Since $c_\beta(g,h)^2=1$, we have
\[
\alpha_g^{\otimes2}\circ\alpha_h^{\otimes2}=c_\beta(g,h)^2\alpha_{gh}^{\otimes2}=\alpha_{gh}^{\otimes2}.
\]
Hence the automorphisms $\alpha_h^{\otimes2}$ define an $H$-linearization of $L^{\otimes2}$.

For each $i=1,\ldots,5$, choose a point $P_i\in E_i$ whose stabilizer is $\langle k_i\rangle$. Since $k_i^2=1$, we have
\[
\alpha_{k_i}^2=c_\beta(k_i,k_i)\operatorname{id}_L.
\]
Consequently, if $\alpha_{k_i}$ acts on $L_{P_i}$ by multiplication by a scalar $\lambda_i\in\mathbb{C}^*$, then
\[
\lambda_i^2=c_\beta(k_i,k_i)=(-1)^{b_\beta(k_i,k_i)}.
\]
Thus the action of $k_i$ on $(L^{\otimes2})_{P_i}$ is multiplication by $(-1)^{b_\beta(k_i,k_i)}$. By the preceding computation, we obtain
\[
\bigl((-1)^{b_\beta(k_i,k_i)}\bigr)_{i=1}^5=(+1,+1,+1,+1,-1).
\]
These are the characters of the corresponding stabilizers acting on the fibers of $L^{\otimes 2}$ at the chosen points $P_i$.

On the other hand, since $E_5$ is an $H$-invariant divisor, $\mathcal{O}_C(-E_5)$ admits its natural $H$-linearization. At $P_5$, we may choose a local parameter $v$ such that $k_5^*v=-v$. Since $v$ is a local generator of $\mathcal{O}_C(-E_5)$, the action of $k_5$ on the fiber of $\mathcal{O}_C(-E_5)$ at $P_5$ is multiplication by $-1$.

Moreover, since $E_5$ is disjoint from $E_i$ for $i\neq5$, the stabilizer characters of $\mathcal{O}_C(-E_5)$ along these fibers are trivial. It follows that the stabilizer characters of $\mathcal{O}_C(-E_5)$ at the chosen points $P_i$ are also given by $(+1,+1,+1,+1,-1)$.

Therefore, with the induced $H$-linearization, the line bundle
\[
\mathcal{L}:=L^{\otimes2}\otimes\mathcal{O}_C(-E_5)
\]
has trivial stabilizer action on the fiber at each $P_i$, since
\[
(+1,+1,+1,+1,-1)\cdot
(+1,+1,+1,+1,-1)
=(+1,+1,+1,+1,+1),
\]
where the product is taken componentwise. 

\medskip

Since the action of $H$ is transitive on each reduced fiber $E_i$, the stabilizer action is trivial at every point of $E_i$. At unramified points, all stabilizers are trivial. Hence, by the descent lemma (see \cite[Theorem~4.2.15]{HL97}), there exists a line bundle $M\in\operatorname{Pic}(\mathbb{P}^1)$ such that $\mathcal{L}\cong\pi^*M$, or equivalently,
\[
L^{\otimes2}\cong\mathcal{O}_C(E_5)\otimes\pi^*M.
\]

Set $n:=\deg M\in\mathbb{Z}$. Since every line bundle of degree $n$ on $\mathbb{P}^1$ is isomorphic to $\mathcal{O}_{\mathbb{P}^1}(np_1)$, we have
\[
M\cong\mathcal{O}_{\mathbb{P}^1}(np_1).
\]
As $\pi^*(p_1)=2E_1$, it follows that
\[
\begin{aligned}
L^{\otimes2}
&\cong\mathcal{O}_C(E_5)\otimes\pi^*M\\
&\cong\mathcal{O}_C(E_5)\otimes\mathcal{O}_C(2nE_1)\\
&\cong\mathcal{O}_C(E_5+2nE_1).
\end{aligned}
\]

We now define
\[
\theta_C:=L\otimes\mathcal{O}_C(-nE_1).
\]
Since both $L$ and $E_1$ are $H$-invariant, the line bundle $\theta_C$ is $H$-invariant. Moreover, by Lemma~\ref{K_C}, we obtain
\[
\begin{aligned}
\theta_C^{\otimes2}
&\cong L^{\otimes2}\otimes\mathcal{O}_C(-2nE_1)\\
&\cong\mathcal{O}_C(E_5+2nE_1)
       \otimes\mathcal{O}_C(-2nE_1)\\
&\cong\mathcal{O}_C(E_5)\\
&\cong K_C.
\end{aligned}
\]
Hence $\theta_C$ is an $H$-invariant theta characteristic on $C$.

Furthermore, since the $H$-invariant divisor $E_1$ induces a natural $H$-linearization of $\mathcal{O}_C(E_1)$, we have $\delta_H^C(\mathcal{O}_C(E_1))=0$. Since $\delta_H^C$ is a group homomorphism, we obtain
\[
\begin{aligned}
\delta_H^C(\theta_C)
&=\delta_H^C
  \bigl(L\otimes\mathcal{O}_C(-nE_1)\bigr)\\
&=\delta_H^C(L)
  -n\delta_H^C(\mathcal{O}_C(E_1))\\
&=y\\
&=x+\varphi^*x.
\end{aligned}
\]

\medskip

\begin{theorem}\label{thm num}
$\theta_C\boxtimes\theta_C$ admits a $G$-linearization and descends to $S=(C\times C)/G$. Consequently, $\operatorname{Num}(S)$ is even.
\end{theorem} 
\begin{proof}
First, we show that the line bundle $\theta_C\boxtimes\theta_C$ on $X=C\times C$ is $G$-invariant. Let $\operatorname{pr}_i:X\to C$, $i=1,2$, be the natural projections. By the definition of the mixed action, we have
\[
\begin{aligned}
\operatorname{pr}_1\circ h &=h\circ\operatorname{pr}_1,\\
\operatorname{pr}_2\circ h &=\varphi(h)\circ\operatorname{pr}_2
\end{aligned}
\]
for every $h\in H$, and
\[
\operatorname{pr}_1\circ t=\operatorname{pr}_2, \qquad \operatorname{pr}_2\circ t=\tau\circ\operatorname{pr}_1.
\]

Since $\theta_C$ is $H$-invariant, for every $h\in H$, we obtain
\[
\begin{aligned}
h^*(\theta_C\boxtimes\theta_C)&=h^*(\operatorname{pr}_1^*\theta_C\otimes\operatorname{pr}_2^*\theta_C)\\
&\cong\operatorname{pr}_1^*(h^*\theta_C) \otimes\operatorname{pr}_2^* (\varphi(h)^*\theta_C)\\
&\cong\operatorname{pr}_1^*\theta_C \otimes\operatorname{pr}_2^*\theta_C\\
&=\theta_C\boxtimes\theta_C.
\end{aligned}
\]
Moreover, since $\tau=t^2\in H$, we have
\[
\begin{aligned}
t^*(\theta_C\boxtimes\theta_C)
&=t^*(\operatorname{pr}_1^*\theta_C \otimes\operatorname{pr}_2^*\theta_C)\\
&\cong\operatorname{pr}_2^*\theta_C \otimes\operatorname{pr}_1^*(\tau^*\theta_C)\\
&\cong\operatorname{pr}_2^*\theta_C \otimes\operatorname{pr}_1^*\theta_C\\
&\cong\theta_C\boxtimes\theta_C.
\end{aligned}
\]
Since $G=\langle H,t\rangle$, we conclude that $\theta_C\boxtimes\theta_C\in\operatorname{Pic}(X)^G$. By the above result and naturality of the obstruction maps, we obtain the following commutative diagram:
\[
\begin{tikzcd}[column sep=large,row sep=large]
\operatorname{Pic}(C)^H
\arrow[r,"\delta_H^C"]
\arrow[d,"L\mapsto L\boxtimes L"']
&
H^2(H,\mathbb C^*)
\arrow[d,"\operatorname{cor}_H^G"]
\\
\operatorname{Pic}(X)^G
\arrow[r,"\delta_G^X"']
&
H^2(G,\mathbb C^*).
\end{tikzcd}
\]
By the construction of $\theta_C$, we have $\delta_H^C(\theta_C)=x+\varphi^*x$. By Lemma~\ref{act trivially} and the fact that $2x=0$, we obtain
\[
\delta_G^X(\theta_C\boxtimes \theta_C)=\operatorname{cor}^G_H(\delta_H^C(\theta_C))=\operatorname{cor}^G_H(x+\varphi^*x)=\operatorname{cor}^G_H(2x)=\operatorname{cor}^G_H(0)=0.
\]
Thus $\theta_C\boxtimes\theta_C$ is $G$-linearizable. By Lemma~\ref{K_s 2-div}, $\operatorname{Num}(S)$ is even. 
\end{proof}

\bigskip
\section{The case $G=G(256,3678)$ or $G(256,3679)$}\label{section4}

In this section, we consider the remaining four families, corresponding to $G=G(256,3678)$ or $G(256,3679)$. In all four cases, we have $H\cong G(128,36)$. Let $C$ be a smooth projective curve of genus $17$ equipped with an $H$-action such that the quotient map $\pi:C\to C/H\cong\mathbb{P}^1$ has signature $(0;[4,4,4])$.

\medskip

Set $N:=[H,H]$, $H^{ab}:=H/N$, $Q:=G/H$, $X:=C\times C$, and $B:=C/N$, and let $q:C\to B$ be the quotient map. Also, the automorphism $\varphi$ of $H$ induces an automorphism $\overline{\varphi}$ of $H^{ab}$.

\begin{proposition}\label{Res}
With the notation above, the following hold.\\
(1) $\operatorname{res}_H^G:H^2(G,\mathbb{C}^*)\longrightarrow H^2(H,\mathbb{C}^*)$ is injective.\\
(2) The induced automorphism $\overline{\varphi}$ satisfies
\[
\overline{\varphi}^*=-\operatorname{id}
\quad\text{on } H^2(H^{ab},\mathbb{C}^*).
\]
\end{proposition}

\begin{proof}
(1) By the computations in Appendix~\ref{sigma}, we have $H^1(Q,\widehat H)=0$ in all four cases under consideration. Hence the assertion follows from Corollary~\ref{restriction-injectivity}.

\medskip

(2) Recall that the exterior square of an abelian group $A$ is defined by
\[
A\wedge A:=(A\otimes_{\mathbb{Z}}A)/\langle a\otimes a\mid a\in A\rangle.
\]
By \cite[Theorem~2.6.7]{K87}, there is a natural isomorphism
\[
H^2(A,\mathbb{C}^*)\cong\operatorname{Hom}(A\wedge A,\mathbb{C}^*).
\]

In our case, $H^{ab}\cong(\mathbb{Z}/4)^2$. Let $e_1,e_2$ be a $\mathbb{Z}/4$-basis of $H^{ab}$. Then $H^{ab}\wedge H^{ab}=\langle e_1\wedge e_2\rangle\cong\mathbb{Z}/4$, and hence
\[
H^2(H^{ab},\mathbb{C}^*)\cong\operatorname{Hom}(\mathbb{Z}/4,\mathbb{C}^*)\cong\mathbb{Z}/4.
\]

Let $M=
\begin{pmatrix}
a&b\\
c&d
\end{pmatrix}
\in\operatorname{GL}_2(\mathbb{Z}/4)$ be the matrix representing $\overline{\varphi}$ with respect to the ordered basis $(e_1,e_2)$. By the naturality of the above isomorphism,
the pullback $\overline{\varphi}^*$ on
$H^2(H^{ab},\mathbb{C}^*)$ corresponds to precomposition
with the induced automorphism
\[
\bigwedge^2 M:
H^{ab}\wedge H^{ab}\longrightarrow H^{ab}\wedge H^{ab}.
\]
A direct computation gives
\begin{align*}
(\bigwedge^2 M)(e_1\wedge e_2)
&=(Me_1)\wedge(Me_2)\\
&=(ae_1+ce_2)\wedge(be_1+de_2)\\
&=ad(e_1\wedge e_2)+bc(e_2\wedge e_1)\\
&=(ad-bc)(e_1\wedge e_2)\\
&=\det(M)(e_1\wedge e_2).
\end{align*}
Therefore, $\overline{\varphi}^*$ acts on
$H^2(H^{ab},\mathbb{C}^*)$ as multiplication by $\det(M)$.

As shown in Appendix~\ref{sigma}, with respect to
the ordered basis $([r_1],[r_2])$ of $H^{ab}$,
the automorphism $\overline{\varphi}$ is represented
in all four cases by the matrix
\[
M_\sigma=
\begin{pmatrix}
-1&2\\
2&1
\end{pmatrix}
\in\operatorname{GL}_2(\mathbb{Z}/4).
\]
Since the determinant is independent of the choice
of basis, we obtain
\[
\det(M)=\det(M_\sigma)=-5\equiv-1\pmod{4}.
\]
Consequently, $\overline{\varphi}^*=-\operatorname{id}$
on $H^2(H^{ab},\mathbb{C}^*)$.
\end{proof}

\medskip

Now, we construct $H$-invariant theta characteristic.

\medskip

Let $\Gamma=\langle x,y\mid x^4=y^4=(xy)^4=1\rangle$ be the orbifold fundamental group associated with the signature $(0;[4,4,4])$. Let $\psi:\Gamma\twoheadrightarrow H$ be the corresponding surjective homomorphism and $p:H\twoheadrightarrow H^{ab}$ the canonical projection.
Set
\[
k_1:=\psi(x),\qquad k_2:=\psi(y),\qquad k_3:=\psi((xy)^{-1}).
\]
By the branching data, each $k_i$ has order four.

We first determine the abelianization of $\Gamma$. Writing $\Gamma^{ab}$ additively, the defining relations of $\Gamma$ become $4[x]=4[y]=4([x]+[y])=0$, where $[x]$ and $[y]$ denote the images of $x$ and $y$ in $\Gamma^{ab}$, respectively. Since the third relation is redundant, we obtain
\[
\Gamma^{ab}\cong(\mathbb{Z}/4)^2.
\]

The surjective homomorphism
$\overline{\psi}:=p\circ\psi:\Gamma\to H^{ab}$
factors through the abelianization of $\Gamma$,
inducing a surjective homomorphism
\[
\Gamma^{ab}\longrightarrow H^{ab}.
\]
Since both groups are isomorphic to $(\mathbb{Z}/4)^2$,
this homomorphism is an isomorphism.

\medskip

\begin{lemma}
$N$ acts freely on $C$. In particular, $g(B)=3$. 
\end{lemma}

\begin{proof}
If $k_i^m\in N$, then $1=p(k_i^m)=p(k_i)^m$. Under the isomorphism $\Gamma^{ab}\cong H^{ab}$, the elements $p(k_1),p(k_2),p(k_3)$ correspond to $[x],[y],-[x]-[y]$, respectively. Hence each $p(k_i)$ has order four. Since $p(k_i)$ has order four, we have $4\mid m$. As $k_i$ also has order four, it follows that $k_i^m=1$. Thus,
\[
N\cap\langle k_i\rangle=\{1\} \quad\text{for all }i=1,2,3.
\]
Since $N$ is normal in $H$, we have $N\cap g\langle k_i\rangle g^{-1}=g(N\cap\langle k_i\rangle)g^{-1}=\{1\}$ for every $g\in H$. As every nontrivial point stabilizer of the $H$-action on $C$ is conjugate to one of the $\langle k_i\rangle$, we conclude that $N$ acts freely on $C$. 

Consequently, the quotient morphism $q:C\to B$ is an \'{e}tale covering of degree $|N|=8$. Considering the composition $C\xrightarrow{q}B\xrightarrow{r}C/H\cong\mathbb P^1$, we see that the induced covering $r:B\to C/H$ has the same signature $[4,4,4]$ as the original covering $C\to C/H$. Hence, by the Riemann--Hurwitz formula, we obtain $g(B)=3$.
\end{proof}

\medskip

The homomorphism $\psi$ and $\overline{\psi}$ give a commutative diagram with exact rows:
\[
\begin{tikzcd}[column sep=1.4em,row sep=1.4em]
1\arrow[r]&\pi_1(C)\arrow[r,hook]\arrow[d,hook,"q_*"']&
\Gamma\arrow[r,two heads,"\psi"]\arrow[d,equal]&H\arrow[r]\arrow[d,two heads,"p"]&1\\
1\arrow[r]&\pi_1(B)\arrow[r,hook]&\Gamma\arrow[r,two heads,"\bar\psi"']&H^{ab}\arrow[r]&1 .
\end{tikzcd}
\]
Since $\Gamma^{ab}\to H^{ab}$ is an isomorphism, $\pi_1(B)=\ker\overline{\psi}=[\Gamma,\Gamma]$. Under these identifications,
$q_*$ is the inclusion map. 

\medskip

Recall the exact sequence \eqref{eq:exact}. Applying it to our setting, we obtain the following commutative diagram with exact rows:
\[
\begin{tikzcd}[column sep=2.8em,row sep=2.5em]
0 \arrow[r] & \operatorname{Hom}(H^{ab},\mathbb{C}^*) \arrow[r] \arrow[d,"\cong"']  & \operatorname{Pic}(H^{ab};B) \arrow[r]  \arrow[d,"\cong"'] &\operatorname{Pic}(B)^{H^{ab}}  \arrow[r]  \arrow[d,"\cong"']& H^{2}(H^{ab},\mathbb{C}^*) \arrow[r]  \arrow[d,"\cong"']& 0 \\ [2pt]
0 \arrow[r]& (\mathbb{Z}/4)^2\arrow[r]& 4\mathbb{Z}\oplus(\mathbb{Z}/4)^2\arrow[r]& 
\left\{
\begin{array}{c}
2\mathbb{Z}\oplus\mathbb{Z}/2\\
\text{or}\\
4\mathbb{Z}\oplus\mathbb{Z}/4
\end{array}
\right.\arrow[r]& \mathbb{Z}/4 \arrow[r]& 0.
\end{tikzcd}
\]
(For the computation of the group of $H^{ab}$-equivariant line bundles, we refer to \cite{CKKL26, D99}.)

\medskip

To determine the above exact sequence explicitly, we first compute the group of $H^{ab}$-invariant torsion line bundles on $B$. Recall the following theorem.

\begin{theorem}[Narasimhan--Seshadri theorem {\cite[Theorem~4.2]{N26}, \cite{NS65}}]
Let $C$ be a compact Riemann surface and let $U(1):=\{z\in\mathbb{C}^*\mid |z|=1\}$. For every holomorphic line bundle $L$ of degree zero on $C$, there exists a unique unitary representation $\rho:\pi_1(C)\longrightarrow U(1)$ such that $L\cong E_\rho$, where $E_\rho$ denotes the flat holomorphic line bundle associated with $\rho$. Moreover, there are natural isomorphisms
\[
\operatorname{Pic}^0(C)
\cong H^1(C,U(1))
\cong \operatorname{Hom}(H_1(C,\mathbb{Z}),U(1))
\cong \operatorname{Hom}(\pi_1(C),U(1)),
\]
where $U(1)$ in $H^1(C,U(1))$ is regarded as a constant sheaf.
\end{theorem}

Applying the above theorem to the morphism $q:C\to B$, we obtain the following:
\begin{equation}\label{diagram}
\begin{tikzcd}[column sep=large,row sep=large]
\operatorname{Pic}^0(B)
\arrow[r,"\cong"]
\arrow[d,"q^*"']
&
\operatorname{Hom}(\pi_1(B),U(1))
\arrow[d,"-\circ q_*"]
\\
\operatorname{Pic}^0(C)
\arrow[r,"\cong"']
&
\operatorname{Hom}(\pi_1(C),U(1)).
\end{tikzcd}
\end{equation}
For a line bundle $L\in\operatorname{Pic}^0(B)$, we denote by $\chi_L$ the corresponding unitary character.

\medskip
\begin{lemma}\label{invariant-char}
There is a natural isomorphism
\[
\operatorname{Pic}^0(B)^{H^{ab}}\cong\operatorname{Hom}\left(\frac{[\Gamma,\Gamma]}{[\Gamma,[\Gamma,\Gamma]]},U(1)\right).
\]
\end{lemma}

\begin{proof}
By the naturality of the isomorphisms in the Narasimhan--Seshadri theorem, we have
\[
\operatorname{Pic}^0(B)^{H^{ab}}\cong\operatorname{Hom}(\pi_1(B),U(1))^{H^{ab}}.
\]
Under the identifications
\[
\pi_1(B)=[\Gamma,\Gamma], \qquad H^{ab}\cong\Gamma/[\Gamma,\Gamma],
\]
the action of $H^{ab}$ on the character group $\operatorname{Hom}([\Gamma,\Gamma],U(1))$ is induced by conjugation in $\Gamma$.

More precisely, let $\overline{\gamma}$ denote the image of $\gamma\in\Gamma$ under $\overline{\psi}:\Gamma\to H^{ab}$. For a character $\chi:[\Gamma,\Gamma]\to U(1)$, the action of $\overline{\gamma}$ on $\chi$ is given by
\[
(\overline{\gamma}\cdot\chi)(u) =\chi(\gamma^{-1}u\gamma), \qquad u\in[\Gamma,\Gamma].
\]
This action is independent of the choice of the representative $\gamma$, since every character of $[\Gamma,\Gamma]$ is invariant under its inner automorphisms.

Now let $\chi\in\operatorname{Hom}([\Gamma,\Gamma],U(1))$. Then
\[
\begin{aligned}
\chi\text{ is }H^{ab}\text{-invariant} &\iff \chi(\gamma u\gamma^{-1})=\chi(u) \quad\text{for all }\gamma\in\Gamma,\  u\in[\Gamma,\Gamma]\\
&\iff \chi(\gamma u\gamma^{-1})\chi(u)^{-1}=1 \quad\text{for all }\gamma\in\Gamma,\ u\in[\Gamma,\Gamma]\\
&\iff \chi([\gamma,u])=1\quad\text{for all }\gamma\in\Gamma,\ u\in[\Gamma,\Gamma]\\
&\iff [\Gamma,[\Gamma,\Gamma]] \subseteq\ker\chi.
\end{aligned}
\]

Thus, the $H^{ab}$-invariant characters of $[\Gamma,\Gamma]$ are precisely those which factor through the quotient $[\Gamma,\Gamma]/[\Gamma,[\Gamma,\Gamma]]$. Consequently,
\[
\operatorname{Hom}([\Gamma,\Gamma],U(1))^{H^{ab}} \cong \operatorname{Hom}\left( \frac{[\Gamma,\Gamma]}{[\Gamma,[\Gamma,\Gamma]]}, U(1)\right),
\]
which proves the assertion.
\end{proof}

\medskip

\begin{lemma}\label{iso}
The surjective homomorphism $\psi:\Gamma\twoheadrightarrow H$
induces an isomorphism
\[
\frac{[\Gamma,\Gamma]}{[\Gamma,[\Gamma,\Gamma]]}
\xrightarrow{\sim}
\frac{[H,H]}{[H,[H,H]]}
\cong\mathbb{Z}/2.
\]
In particular,
$\pi_1(C)\subseteq[\Gamma,[\Gamma,\Gamma]]$.
\end{lemma}

\begin{proof}
Recall that $\Gamma=\langle x,y\mid x^4=y^4=(xy)^4=1\rangle$. Set
\[
\overline{\Gamma}:=\Gamma/[\Gamma,[\Gamma,\Gamma]],
\]
and denote the images of $x$ and $y$ in $\overline{\Gamma}$ by $\overline{x}$ and $\overline{y}$, respectively. By the definition of $\overline{\Gamma}$, its commutator subgroup
\[
[\overline{\Gamma},\overline{\Gamma}]=\frac{[\Gamma,\Gamma]}{[\Gamma,[\Gamma,\Gamma]]}
\]
is contained in the center of $\overline{\Gamma}$. Set
\[
z:=[\overline{y},\overline{x}]=\overline{y}\,\overline{x}\, \overline{y}\,^{-1}\,\overline{x}\,^{-1}.
\]
Since $z$ is central, we have
\[
\overline{y}\,\overline{x}\,=\overline{x}\,\overline{y}\,z.
\]
Moreover, the quotient $\overline{\Gamma}/\langle z\rangle$ is generated by the commuting images of $\overline{x}$ and $\overline{y}$, and hence is abelian. It follows that $[\overline{\Gamma},\overline{\Gamma}] \subseteq\langle z\rangle$. The reverse inclusion follows from the definition of $z$. Consequently,
\[
[\overline{\Gamma},\overline{\Gamma}]=\langle z\rangle.
\]

We now determine the possible order of $z$. By induction on $k$, using the centrality of $z$, we obtain
\[
\overline{y}\,\overline{x}^{k}=\overline{x}^{k}\,\overline{y}\,z^k
\]
for every positive integer $k$. Taking $k=4$ and using $\overline{x}^{\,4}=1$, we obtain
\[
\overline{y}=\overline{y}\,z^4,
\]
and hence $z^4=1$.

On the other hand, using the relation $\overline{y}\,\overline{x} =\overline{x}\,\overline{y}\,z$, we compute
\[
\begin{aligned}
(\overline{x}\,\overline{y})^2
&=\overline{x}^{2}\,\overline{y}^{2}\,z,\\
(\overline{x}\,\overline{y})^3
&=\overline{x}^{3}\,\overline{y}^{3}\,z^3,\\
(\overline{x}\,\overline{y})^4
&=\overline{x}^{4}\,\overline{y}^{4}\,z^6.
\end{aligned}
\]
Since $\overline{x}^{\,4}=\overline{y}^{\,4} =(\overline{x}\,\overline{y})^4=1$, we obtain $z^6=1$. Combining this with $z^4=1$, we obtain
\[
z^2=z^6(z^4)^{-1}=1.
\]
Thus
\[
\frac{[\Gamma,\Gamma]}{[\Gamma,[\Gamma,\Gamma]]}=[\overline{\Gamma},\overline{\Gamma}]=\langle z\rangle
\]
is a cyclic group of order at most two.

\medskip

We next consider the homomorphism $\psi:\Gamma\twoheadrightarrow H$. By the surjectivity of $\psi$, we have
\[
\psi([\Gamma,\Gamma]) =[\psi(\Gamma),\psi(\Gamma)] =[H,H],
\]
and similarly,
\[
\begin{aligned}
\psi([\Gamma,[\Gamma,\Gamma]])
&=[\psi(\Gamma),\psi([\Gamma,\Gamma])]\\
&=[H,[H,H]].
\end{aligned}
\]
Hence $\psi$ induces a surjective homomorphism
\[
\psi': \frac{[\Gamma,\Gamma]}{[\Gamma,[\Gamma,\Gamma]]} \twoheadrightarrow \frac{[H,H]}{[H,[H,H]]}.
\]

Recall that $H\cong G(128,36)$ is a nonabelian group of order $2^7$. Since $H$ is a finite $2$-group, it is nilpotent. Suppose that $[H,H]=[H,[H,H]]$. Then
\[
[H,H]=[H,[H,H]]=[H,[H,[H,H]]]=\cdots.
\]
Since $H$ is nilpotent, its lower central series eventually become trivial. This contradicts the fact that $[H,H]\neq\{1\}$, as $H$ is nonabelian. Therefore,
\[
\frac{[H,H]}{[H,[H,H]]}\neq\{1\}.
\]

Since $\psi'$ is surjective and its domain is a cyclic group of order at most two, both its domain and codomain must be cyclic groups of order two. Consequently, $\psi'$ is an isomorphism, and we obtain
\[
\frac{[\Gamma,\Gamma]}{[\Gamma,[\Gamma,\Gamma]]} \xrightarrow[\psi']{\sim} \frac{[H,H]}{[H,[H,H]]} \cong\mathbb{Z}/2.
\]

\medskip

It remains to prove that $\pi_1(C)\subseteq[\Gamma,[\Gamma,\Gamma]]$. Recall that $\pi_1(C)=\ker\psi\subseteq\ker\overline{\psi}=[\Gamma,\Gamma]$. Let $u\in\pi_1(C)$. Since $\psi(u)=1$, we have
\[
\begin{aligned}
\psi'\bigl(u[\Gamma,[\Gamma,\Gamma]]\bigr)
&=\psi(u)[H,[H,H]]\\
&=[H,[H,H]].
\end{aligned}
\]
By the injectivity of $\psi'$, it follows that $u[\Gamma,[\Gamma,\Gamma]]=[\Gamma,[\Gamma,\Gamma]]$, and hence $u\in[\Gamma,[\Gamma,\Gamma]]$. This proves that $\pi_1(C)\subseteq[\Gamma,[\Gamma,\Gamma]]$.
\end{proof}

\medskip

Combining Lemmas~\ref{invariant-char} and \ref{iso}, we obtain
\[
\operatorname{Pic}^0(B)^{H^{ab}}\cong\operatorname{Hom}(\mathbb{Z}/2,U(1))\cong\mathbb{Z}/2.
\]

Summarizing the above results, we obtain the following commutative diagram with exact rows:

\[
\begin{tikzcd}[column sep=2.8em,row sep=2.5em]
0 \arrow[r] & \operatorname{Hom}(H^{ab},\mathbb{C}^*) \arrow[r] \arrow[d,"\cong"']  & \operatorname{Pic}(H^{ab};B) \arrow[r]  \arrow[d,"\cong"'] &\operatorname{Pic}(B)^{H^{ab}}  \arrow[r]  \arrow[d,"\cong"']& H^{2}(H^{ab},\mathbb{C}^*) \arrow[r]  \arrow[d,"\cong"']& 0 \\ [2pt]
0 \arrow[r]& (\mathbb{Z}/4)^2\arrow[r]& 4\mathbb{Z}\oplus(\mathbb{Z}/4)^2\arrow[r]& 2\mathbb{Z}\oplus\mathbb{Z}/2 \arrow[r]& \mathbb{Z}/4 \arrow[r]& 0.
\end{tikzcd}
\]

Let $\tau_B$ denote the unique nontrivial element of $\operatorname{Pic}^0(B)^{H^{ab}}$, and let $\eta$ be an $H^{ab}$-invariant line bundle of degree two on $B$.

\begin{corollary}\label{pullback}
The line bundle $\tau_B$ becomes trivial after pullback to $C$, that is,
\[
q^*\tau_B\cong\mathcal{O}_C.
\]
\end{corollary}

\begin{proof}
Let $\chi_{\tau_B}:\pi_1(B)\longrightarrow U(1)$ be the unitary character corresponding to $\tau_B$. By Lemma~\ref{invariant-char}, the character $\chi_{\tau_B}$ factors through the quotient
\[
\pi_1(B)=[\Gamma,\Gamma]\longrightarrow\frac{[\Gamma,\Gamma]}{[\Gamma,[\Gamma,\Gamma]]}.
\]
In particular, $[\Gamma,[\Gamma,\Gamma]]\subseteq\ker\chi_{\tau_B}$. On the other hand, by Lemma~\ref{iso}, we have
\[
q_*\pi_1(C)=\pi_1(C)\subseteq[\Gamma,[\Gamma,\Gamma]]\subseteq\ker\chi_{\tau_B}.
\]
It follows that $(\chi_{\tau_B}\circ q_*)(\pi_1(C))=1$. 
By the commutative diagram~\eqref{diagram}, $\chi_{q^*{\tau_B}}=\chi_{\tau_B}\circ q_*$ and
\[
q^*\tau_B\simeq\mathcal{O}_C \iff \chi_{\tau_B}\circ q_*=1 .
\]
Thus, the unitary character corresponding to $q^*\tau_B$ is given by $\chi_{q^*{\tau_B}}=\chi_{\tau_B}\circ q_*=1$. Hence, we conclude that $q^*\tau_B\simeq\mathcal O_C$.
\end{proof}

\begin{corollary}\label{theta}
The line bundle $\theta_C:=q^*\eta$ is an $H$-invariant theta characteristic of degree $16$.
\end{corollary}
\begin{proof}
Since $\deg\eta=2$ and $g(B)=3$, we have $\deg(\eta^{\otimes2})=4=\deg K_B$. Hence
\[
K_B\otimes\eta^{-2}\in\operatorname{Pic}^0(B)^{H^{ab}}=\{\mathcal O_B,\tau_B\}.
\]
Since $\deg\eta=2$ and the degrees of $H^{ab}$-linearizable line bundles form $4\mathbb{Z}$, the obstruction class $\delta_{H^{ab}}^B(\eta)$ generates $H^2(H^{ab},\mathbb{C}^*)\cong\mathbb{Z}/4$. Moreover, $K_B$ admits its natural $H^{ab}$-linearization.
Hence
\[
\delta_{H^{ab}}^B(K_B\otimes\eta^{-2})=-2\delta_{H^{ab}}^B(\eta)\neq0.
\]
It follows that $K_B\otimes\eta^{-2}\cong\tau_B$. 

For every $h\in H$, the equivariance of $q$ gives $q\circ h=p(h)\circ q$. Since $\eta$ is $H^{ab}$-invariant, we obtain $h^*q^*\eta\simeq q^*p(h)^*\eta\simeq q^*\eta$. Thus $\theta_C=q^*\eta$ is $H$-invariant. Since $q$ is \'{e}tale, $q^*K_B\simeq K_C$. Moreover, by Corollary~\ref{pullback}, we have $q^*\tau_B\simeq\mathcal O_C$. Consequently,
\[
\theta_C^{\otimes2}=(q^*\eta)^{\otimes2}\simeq q^*(\eta^{\otimes2})\simeq q^*(K_B\otimes\tau_B)\simeq q^*K_B\simeq K_C.
\]
Hence $\theta_C$ is an $H$-invariant theta characteristic. Also, since $\deg q=8$, we have 
\[
\deg\theta_C=(\deg q)(\deg\eta)=16.
\]
\end{proof}

\medskip

Finally, we prove that $\operatorname{Num}(S)$ is even.

\begin{theorem}
$\theta_C\boxtimes\theta_C$ admits a $G$-linearization and descends to $S=(C\times C)/G$. Consequently, $\operatorname{Num}(S)$ is even.
\end{theorem} 
\begin{proof}
As in the proof of Theorem~\ref{thm num}, the $H$-invariance of $\theta_C$ implies that $\theta_C\boxtimes\theta_C$ is $G$-invariant.

Let $\operatorname{pr}_i:X\to C$, $i=1,2$, be the natural projections. Since
\[
\operatorname{pr}_1\circ h=h\circ\operatorname{pr}_1,
\qquad
\operatorname{pr}_2\circ h
=\varphi(h)\circ\operatorname{pr}_2
\]
for every $h\in H$, the naturality of the obstruction maps gives
\[
\delta_H^X(\operatorname{pr}_1^*\theta_C)=\delta_H^C(\theta_C)
\quad\text{and}\quad
\delta_H^X(\operatorname{pr}_2^*\theta_C)=\varphi^*\delta_H^C(\theta_C).
\]
Since $\delta_H^X$ is a group homomorphism, we obtain
\[
\begin{aligned}
\delta_H^X(\theta_C\boxtimes\theta_C)&=\delta_H^X(\operatorname{pr}_1^*\theta_C\otimes\operatorname{pr}_2^*\theta_C)\\
&=\delta_H^X(\operatorname{pr}_1^*\theta_C)+\delta_H^X(\operatorname{pr}_2^*\theta_C)\\
&=\delta_H^C(\theta_C)+\varphi^*\delta_H^C(\theta_C).
\end{aligned}
\]

By the naturality of the obstruction maps with respect to restriction, we have
\[
\operatorname{res}_H^G\bigl(\delta_G^X(\theta_C\boxtimes\theta_C)\bigr)=\delta_H^X(\theta_C\boxtimes\theta_C).
\]
Since $\operatorname{res}_H^G$ is injective by Proposition~\ref{Res}(1), we obtain
\[
\delta_G^X(\theta_C\boxtimes\theta_C)=0\iff \delta_H^X(\theta_C\boxtimes\theta_C)=0.
\]

Moreover,
\begin{align*}
\delta_H^X(\theta_C\boxtimes\theta_C)&=\delta_H^C(\theta_C) +\varphi^*\delta_H^C(\theta_C)\\
&=\delta_H^C(q^*\eta) +\varphi^*\delta_H^C(q^*\eta)
&&\text{(Corollary~\ref{theta})}\\
&=\operatorname{inf}_{H^{ab}}^H\bigl(\delta_{H^{ab}}^B(\eta)\bigr)+\varphi^*\operatorname{inf}_{H^{ab}}^H \bigl(\delta_{H^{ab}}^B(\eta)\bigr)
&&\text{(Naturality)}\\
&=\operatorname{inf}_{H^{ab}}^H\bigl(\delta_{H^{ab}}^B(\eta)\bigr)+\operatorname{inf}_{H^{ab}}^H\bigl(\overline{\varphi}^*\delta_{H^{ab}}^B(\eta)\bigr)
&&\text{(Functoriality)}\\
&=\operatorname{inf}_{H^{ab}}^H\bigl(\delta_{H^{ab}}^B(\eta)-\delta_{H^{ab}}^B(\eta)\bigr)
&&\text{(Proposition~\ref{Res}(2))}\\
&=0.
\end{align*}
Consequently, $\delta_G^X(\theta_C\boxtimes\theta_C)=0$. Thus $\theta_C\boxtimes\theta_C$ admits a $G$-linearization. This implies that $K_S$ is divisible by $2$ in $\operatorname{Num}(S)$. Therefore, by Lemma~\ref{K_s 2-div}, the intersection form on $\operatorname{Num}(S)$ is even.
\end{proof}

\appendix

\bigskip
\section{Action of $\sigma$ and $H^1(Q,\widehat{H})$}\label{sigma}
Recall that $G=G(256,3678)$ or $G(256,3679)$ and that, in all four cases under consideration, the normal subgroup $H$ of index two is isomorphic to $G(128,36)$. In this section, we explicitly determine the induced action of the nontrivial element $\sigma\in G/H\cong\mathbb{Z}/2$ on $\widehat H:=\operatorname{Hom}(H,\mathbb{C}^*)\cong(\mathbb{Z}/4)^2$. Throughout, we write $\equiv$ for equality in the abelianization $H^{ab}$.

\medskip

Set $G_1:=G(256,3678)$ and $G_2:=G(256,3679)$.
We use the following presentations
\[
G_1=\langle g_1,g_2,g_3\mid\mathcal{R}_1\rangle,
\qquad
G_2=\langle g_1,g_2,g_3\mid\mathcal{R}_2\rangle,
\qquad
H\cong\langle h_1,h_2\mid\mathcal{R}_H\rangle,
\]
where
\[
\mathcal{R}_1=\{R_{1,i}\}_{i=1}^{14},\qquad
\mathcal{R}_2=\{R_{2,i}\}_{i=1}^{13},\qquad
\mathcal{R}_H=\{R_{H,i}\}_{i=1}^{8}.
\]
The defining relators are listed in the following table (see \cite{FP15App}):
\[
\begin{array}{c|l|l|l}
\hline
i & \multicolumn{1}{c|}{G_1}
  & \multicolumn{1}{c|}{G_2}
  & \multicolumn{1}{c}{H}\\
\hline
1 & g_1^4
  & g_1^4
  & h_1^4\\
2 & g_2^4
  & g_2^4
  & h_2^4\\
3 & g_3^4
  & g_3^4
  & h_1h_2^2h_1^{-2}h_2^{-2}h_1\\
4 & g_1g_2g_3^2g_1^{-1}g_2^{-1}
  & g_2g_3^2g_1^{-1}g_2^{-1}g_1
  & (h_2^{-1}h_1h_2h_1)^2\\
5 & g_2^{-1}g_1^2g_3^{-1}g_2^{-1}g_3
  & g_3^{-1}g_2^{-1}g_3^{-1}g_1g_2^{-1}g_1
  & [h_1^{-1},h_2^{-1}]^2\\
6 & g_3g_1^{-1}g_2^{-1}g_3^{-1}g_1^{-1}g_2
  & g_3^{-1}g_2g_3g_2g_1^2
  & (h_1^{-1}h_2^{-1}h_1h_2^{-1})^2\\
7 & g_1g_2g_3g_2^{-1}g_1g_3
  & g_2^{-1}g_1g_2^{-1}g_3^{-1}g_1^{-1}g_3
  & (h_1^{-1}h_2^{-1}h_1^{-2}h_2h_1^{-1})^2\\
8 & g_3g_1^{-1}g_2^{-1}g_1g_2g_3
  & g_1^2g_2^{-1}g_3^{-1}g_2^{-1}g_3
  & (h_2^2h_1^{-1}h_2^2h_1)^2\\
9 & g_2^2g_3g_1^{-1}g_3g_1
  & g_2^{-1}g_3g_2g_1g_3g_1
  & -\\
10 & g_3g_1g_2^{-1}g_3^{-1}g_2^{-1}g_3^{-1}g_1g_3
   & g_1^{-1}g_2^{-1}g_1^2g_3g_1^{-1}g_3^{-1}g_2^{-1}
   & -\\
11 & g_2^{-1}g_1g_2g_1^2g_3^{-2}g_1
   & g_3^{-1}g_2g_3g_2^{-1}g_1^{-2}g_2^{-2}
   & -\\
12 & g_1g_2^2g_1g_3^{-1}g_1g_3^{-1}g_1
   & (g_3^{-1}g_2)^4
   & -\\
13 & g_2^{-2}g_1^{-1}g_3^{-1}g_1g_3^3
   & g_2^{-1}g_1g_2^{-1}g_1g_3^{-1}g_1g_3g_1
   & -\\
14 & g_3^{-1}g_1g_2^{-1}g_3^{-2}g_1^{-1}g_3^2g_2g_3^{-1}
   & -
   & -\\
\hline
\end{array}
\]

\bigskip

For each $i=1,2$, let $T_{i,j}$ denote the $j$-th generating
vector associated with $G_i$, where $1\leq j\leq 3$ for
$i=1$ and $j=1$ for $i=2$.
For a generating vector $T=T_{i,j}=(k_1,k_2,k_3)$,
we write
\[
H=\langle k_1,k_2,k_3\rangle\triangleleft G_i,
\qquad
\pi:G_i\longrightarrow G_i/H\cong\mathbb{Z}/2
\]
for the corresponding index-two subgroup and the canonical
projection, respectively.
The generating vectors under consideration are listed in
the following table (see \cite{FP15App}):
\[
\begin{array}{c|c|c|l}
\hline
G & T & \text{Entry} & \text{Expression in }g_1,g_2,g_3\\
\hline
G_1 & T_{1,1}
& k_1 & g_2g_3\\
& & k_2
& g_3g_2^{-1}g_3^{-1}g_2g_3g_1^{-1}
  g_3g_1g_3g_2g_3^{-2}g_2g_3^2\\
& & k_3
& g_2^{-1}g_3^2g_2^{-1}g_3^{-1}g_2g_3\\
\hline
G_1 & T_{1,2}
& k_1
& g_1g_3^{-2}g_1^{-1}g_3g_1g_3g_2^2\\
& & k_2
& g_3g_2^{-2}g_3^2g_2^{-1}g_3^{-1}g_2g_3\\
& & k_3
& g_1g_3^{-1}g_2^{-2}g_3^2g_1^{-1}
  g_3g_1g_3g_2g_3^{-2}g_2g_3^2\\
\hline
G_1 & T_{1,3}
& k_1
& g_1g_3g_2^{-2}g_3^2g_2^{-1}g_3^{-2}g_2g_3^2\\
& & k_2
& g_1g_2g_3g_1^{-1}g_3g_1g_3g_2^2\\
& & k_3
& g_2g_3^{-2}g_1^{-1}g_3g_1g_3g_2^2\\
\hline
G_2 & T_{2,1}
& k_1 & g_2g_3\\
& & k_2
& g_3g_2^{-1}g_3^{-1}g_2g_3g_1g_3^2
  g_1^{-1}g_3^{-2}g_2^{-1}g_3^{-2}g_2g_3^{-2}\\
& & k_3
& g_2^{-1}g_3^2g_2^{-1}g_3^{-1}g_2g_3\\
\hline
\end{array}
\]

\medskip

We first determine the images of $g_1,g_2,g_3$ under $\pi$.
Writing
\[
x_i:=\pi(g_i)\in\mathbb{Z}/2,\qquad i=1,2,3,
\]
we set $\mathbf{x}:=(x_1,x_2,x_3)$.
Since $G=\langle g_1,g_2,g_3\rangle$ and $\pi$ is surjective,
we have $\mathbf{x}\neq(0,0,0)$.

\medskip

Since $k_1,k_2,k_3\in H=\ker\pi$, we obtain a system of linear equations
\[
\pi(k_1)=\pi(k_2)=\pi(k_3)=0
\]
in the variables $x_1,x_2,x_3$.

\medskip

For example, for $T_{1,3}$, we have
\begin{align*}
\pi(k_1)&=x_1+x_3-2x_2+2x_3-x_2-2x_3+x_2+2x_3=x_1+x_3,\\
\pi(k_2)&=x_1+x_2+x_3-x_1+x_3+x_1+x_3+2x_2=x_1+x_2+x_3,\\
\pi(k_3)&=x_2-2x_3-x_1+x_3+x_1+x_3+2x_2=x_2.
\end{align*}
Hence $x_2=0$ and $x_1=x_3$. Thus, we obtain $\mathbf{x}=(1,0,1)$. The computations for the remaining generating vectors are analogous.

\medskip

To facilitate the subsequent computations, we seek a suitable
choice of generators of $H$ and a representative
$t\in G\setminus H$ of $\sigma$.
To this end, we choose elements $r_1,r_2,t\in G$ satisfying
\[
\pi(r_1)=\pi(r_2)=0,\qquad
\pi(t)=1,\qquad
G=\langle r_1,r_2,t\rangle.
\]

For example, consider the generating vector $T_{1,3}$.
In this case, both $g_1$ and $g_3$ lie outside $H$,
whereas $g_2\in H$. Since
\[
\pi(g_3g_1^{-1})
=\pi(g_3)-\pi(g_1)=1-1=0,
\]
we may take
\[
r_1=g_3g_1^{-1},\qquad r_2=g_2,\qquad t=g_1.
\]
Moreover, since $g_1=t$, $g_2=r_2$, and $g_3=r_1t$,
we have $G=\langle r_1,r_2,t\rangle$.

For all the generating vectors under consideration, the resulting
values of $\pi(k_1),\pi(k_2),\pi(k_3)$ and $\mathbf{x}$,
together with the corresponding choices of $r_1,r_2\in H$
and $t\in G\setminus H$, are summarized in the following table.
\[
\begin{array}{c|ccc|c|ccc}
\hline
T
& \pi(k_1) & \pi(k_2) & \pi(k_3)
& \mathbf{x} & r_1 & r_2 & t\\
\hline
T_{1,1}
& x_2+x_3 & x_3 & x_2
& (1,0,0) & g_3 & g_2 & g_1\\
T_{1,2}
& x_1 & x_3 & x_1+x_3
& (0,1,0) & g_3 & g_1 & g_2\\
T_{1,3}
& x_1+x_3 & x_1+x_2+x_3 & x_2
& (1,0,1) & g_3g_1^{-1} & g_2 & g_1\\
T_{2,1}
& x_2+x_3 & x_3 & x_2
& (1,0,0) & g_3 & g_2 & g_1\\
\hline
\end{array}
\]

\medskip

To determine the induced action of $\sigma$ on $H^{ab}$ with respect to the images of $r_1$ and $r_2$, we first compute the conjugation of $r_1$ and $r_2$ by $t^{-1}$. Since $H$ is normal in $G$ and has index two, we have
\[
t^2,\qquad t^{-1}r_1t,\qquad t^{-1}r_2t\in H.
\]
Using the defining relations of $G_1$ and $G_2$, we shall express these elements in terms of $r_1$ and $r_2$. For ease of comparison with the defining relators, we carry out the computations directly in terms of the original generators $g_1,g_2,g_3$.

\medskip

\noindent
\textbf{The generating vector $T_{1,1}$.}\\
Recall that $(r_1,r_2,t)=(g_3,g_2,g_1)$. Using the defining relations, we obtain
\begin{alignat*}{2}
&(R_{1,5})\qquad&g_2^{-1}g_1^2g_3^{-1}g_2^{-1}g_3=1&\ \Longrightarrow\ g_1^2=g_2g_3^{-1}g_2g_3,\\
&(R_{1,8})&g_3g_1^{-1}g_2^{-1}g_1g_2g_3=1&\ \Longrightarrow\ g_1^{-1}g_2g_1=g_2g_3^2,\\
&(R_{1,9})&g_2^2g_3g_1^{-1}g_3g_1=1&\ \Longrightarrow\ g_1^{-1}g_3g_1=g_3^{-1}g_2^{-2}.
\end{alignat*}
In particular, all three elements $g_1^2$, $g_1^{-1}g_3g_1$, and $g_1^{-1}g_2g_1$ belong to $\langle g_3,g_2\rangle=\langle r_1,r_2\rangle$.

\bigskip

\noindent
\textbf{The generating vector $T_{1,2}$.}\\
Recall that $(r_1,r_2,t)=(g_3,g_1,g_2)$. Using the defining relations, we obtain
\begin{alignat*}{2}
&(R_{1,9})\qquad&g_2^2g_3g_1^{-1}g_3g_1=1&\ \Longrightarrow\ g_2^2=g_1^{-1}g_3^{-1}g_1g_3^{-1},\\
&(R_{1,4},R_{1,3}) &g_1g_2g_3^2g_1^{-1}g_2^{-1}=1 &\ \Longrightarrow\ g_2^{-1}g_1g_2=g_1g_3^{-2}=g_1g_3^2,\\
&(R_{1,7}) &g_1g_2g_3g_2^{-1}g_1g_3=1
&\ \Longrightarrow\ g_2g_3g_2^{-1}=g_1^{-1}g_3^{-1}g_1^{-1}\\
&&&\ \Longrightarrow\ g_2^{-1}g_3g_2 =g_2^{-2}g_1^{-1}g_3^{-1}g_1^{-1}g_2^2.
\end{alignat*}
In particular, since $g_2^2\in\langle g_3,g_1\rangle$, all three elements $g_2^2$, $g_2^{-1}g_3g_2$, and $g_2^{-1}g_1g_2$ belong to $\langle g_3,g_1\rangle=\langle r_1,r_2\rangle$.

\bigskip

\noindent
\textbf{The generating vector $T_{1,3}$.}\\
Recall that $(r_1,r_2,t)=(g_3g_1^{-1},g_2,g_1)$. Using the defining relations, we obtain
\begin{alignat*}{2}
&(R_{1,6})\qquad &g_3g_1^{-1}g_2^{-1}g_3^{-1}g_1^{-1}g_2=1 &\ \Longrightarrow\ (g_3g_1^{-1})g_2^{-1}(g_1g_3)^{-1}g_2=1\\
&&&\ \Longrightarrow\ g_1g_3=g_2(g_3g_1^{-1})g_2^{-1},\\
&(R_{1,9}) &g_2^2g_3g_1^{-1}g_3g_1=1 &\ \Longrightarrow\ g_2^2(g_3g_1^{-1})^2g_1^2=1\\
&&&\ \Longrightarrow\ g_1^2=(g_3g_1^{-1})^{-2}g_2^{-2},\\
&(R_{1,8}) &g_3g_1^{-1}g_2^{-1}g_1g_2g_3=1 &\ \Longrightarrow\ g_1^{-1}g_2g_1=g_2g_3^2.
\end{alignat*}
Moreover, using the expression for $g_1g_3$ obtained from $R_{1,6}$, we have
\begin{align*}
g_3^2&=(g_3g_1^{-1})(g_1g_3)=(g_3g_1^{-1})g_2(g_3g_1^{-1})g_2^{-1},\\ 
g_1^{-1}(g_3g_1^{-1})g_1&=g_1^{-2}(g_1g_3)=g_1^{-2}g_2(g_3g_1^{-1})g_2^{-1}.
\end{align*}
In particular, since $g_1^2,g_3^2\in\langle g_3g_1^{-1},g_2\rangle$, all three elements $g_1^2$, $g_1^{-1}(g_3g_1^{-1})g_1$, and $g_1^{-1}g_2g_1$ belong to $\langle g_3g_1^{-1},g_2\rangle=\langle r_1,r_2\rangle$.

\bigskip

\noindent
\textbf{The generating vector $T_{2,1}$.}\\
Recall that $(r_1,r_2,t)=(g_3,g_2,g_1)$. Using the defining relations, we obtain
\begin{alignat*}{2}
&(R_{2,6})\qquad &g_3^{-1}g_2g_3g_2g_1^2=1 &\ \Longrightarrow\ g_1^2=g_2^{-1}g_3^{-1}g_2^{-1}g_3,\\
&(R_{2,4}) &g_2g_3^2g_1^{-1}g_2^{-1}g_1=1 &\ \Longrightarrow\ g_1^{-1}g_2g_1=g_2g_3^2,\\
&(R_{2,9}) &g_2^{-1}g_3g_2g_1g_3g_1=1 &\ \Longrightarrow\ g_1g_3g_1=g_2^{-1}g_3^{-1}g_2\\
&&&\ \Longrightarrow\
g_1^{-1}g_3g_1=g_1^{-2}g_2^{-1}g_3^{-1}g_2.
\end{alignat*}
In particular, since $g_1^2\in\langle g_3,g_2\rangle$, all three elements $g_1^2$, $g_1^{-1}g_3g_1$, and $g_1^{-1}g_2g_1$ belong to $\langle g_3,g_2\rangle=\langle r_1,r_2\rangle$.

\bigskip

The above identities, expressed in terms of $r_1,r_2,t$, are summarized in the following table.
\[
\begin{array}{c|l|l|l}
\hline
T
& \multicolumn{1}{c|}{t^2}
& \multicolumn{1}{c|}{t^{-1}r_1t}
& \multicolumn{1}{c}{t^{-1}r_2t}\\
\hline
T_{1,1}
& r_2r_1^{-1}r_2r_1
& r_1^{-1}r_2^{-2}
& r_2r_1^2\\
T_{1,2}
& r_2^{-1}r_1^{-1}r_2r_1^{-1}
& t^{-2}r_2^{-1}r_1^{-1}r_2^{-1}t^2
& r_2r_1^2\\
T_{1,3}
& r_1^{-2}r_2^{-2}
& t^{-2}r_2r_1r_2^{-1}
& r_2r_1r_2r_1r_2^{-1}\\
T_{2,1}
& r_2^{-1}r_1^{-1}r_2^{-1}r_1
& t^{-2}r_2^{-1}r_1^{-1}r_2
& r_2r_1^2\\
\hline
\end{array}
\]

\bigskip

We now show that $r_1$ and $r_2$ generate $H$. Set $K:=\langle r_1,r_2\rangle\subseteq H$. By the preceding computations, we have $t^2\in K$ and $t^{-1}Kt\subseteq K$. Since $K$ is finite, we obtain $t^{-1}Kt=K$. Together with $G=\langle K,t\rangle$, this implies that $K\triangleleft G$. Moreover, $G/K=\langle tK\rangle$ and $(tK)^2=K$. Hence
\[
2[H:K]=[G:H][H:K]=[G:K]\leq 2.
\]
Consequently, $H=K=\langle r_1,r_2\rangle$.

\medskip

We now pass to the abelianization in the conjugation relations obtained above, using $r_1r_2\equiv r_2r_1$ and $r_1^4\equiv r_2^4\equiv 1$. For instance, for the generating vector $T_{1,3}$, we have
\begin{align*}
t^{-1}r_1t&=t^{-2}r_2r_1r_2^{-1}\equiv (r_1^{-2}r_2^{-2})^{-1}r_1\equiv r_1^3r_2^2\equiv r_1^{-1}r_2^2,\\
t^{-1}r_2t&=r_2r_1r_2r_1r_2^{-1}\equiv r_1^2r_2.
\end{align*}

\medskip

The analogous computations for the remaining generating vectors yield the same conjugation relations in $H^{ab}$. 

\medskip

Since $H^{ab}\cong(\mathbb{Z}/4)^2$, the images $[r_1]$ and $[r_2]$ of $r_1$ and $r_2$ under the canonical projection $H\to H^{ab}$ form a basis of $H^{ab}$ as a $\mathbb{Z}/4$-module. Consequently, writing $H^{ab}$ additively, in all four cases the induced action of $\sigma$ is given by
\begin{equation}\label{induced-action}
\sigma([r_1])=-[r_1]+2[r_2],\qquad
\sigma([r_2])=2[r_1]+[r_2].
\end{equation}
The corresponding matrix with respect to the ordered basis $([r_1],[r_2])$ is
\[
M_\sigma=
\begin{pmatrix}
-1&2\\
2&1
\end{pmatrix}
\in\operatorname{GL}_2(\mathbb{Z}/4).
\]

\medskip

Having determined the action of $\sigma$ on $H^{ab}$, we now compute the induced action on $\widehat H$. Since $H^{ab}\cong(\mathbb{Z}/4)^2$, we identify $\widehat H$ with $\operatorname{Hom}(H^{ab},\mathbb{Z}/4)$ by choosing an isomorphism between the group of fourth roots of unity and $\mathbb{Z}/4$.

\medskip

Let $x,y$ be the dual basis corresponding to $[r_1],[r_2]$, that is,
\[
x([r_1])=1,\quad x([r_2])=0,\qquad
y([r_1])=0,\quad y([r_2])=1.
\]
Thus $\widehat H=(\mathbb{Z}/4)x\oplus(\mathbb{Z}/4)y$. The induced action of $\sigma$ on $\widehat H$ is given by
\[
(\sigma\cdot\chi)([h])=\chi(\sigma^{-1}([h]))=\chi([t^{-1}ht]),\quad
\text{for every $\chi\in\widehat H$ and $h\in H$}.
\]

Since $\sigma^{-1}=\sigma$, it follows from
\eqref{induced-action} that
\begin{align*}
(\sigma\cdot x)([r_1])
&=x(-[r_1]+2[r_2])=-1,\\
(\sigma\cdot x)([r_2])
&=x(2[r_1]+[r_2])=2,\\
(\sigma\cdot y)([r_1])
&=y(-[r_1]+2[r_2])=2,\\
(\sigma\cdot y)([r_2])
&=y(2[r_1]+[r_2])=1.
\end{align*}
Consequently,
\begin{equation}\label{induced-action-dual}
\sigma(x)=-x+2y,\qquad \sigma(y)=2x+y.
\end{equation}

\bigskip

Using the action determined above, we now compute
$H^1(Q,\widehat H)$.
Recall that, for a cyclic group $\mathbb{Z}/m=\langle s\rangle$
and a $\mathbb{Z}[\mathbb{Z}/m]$-module $A$, the norm element is defined by
\[
\mathcal{N}:=1+s+\cdots+s^{m-1}\in\mathbb{Z}[\mathbb{Z}/m],
\]
where $\mathbb{Z}[\mathbb{Z}/m]$ denotes the integral group ring of $\mathbb{Z}/m$. By \cite[Theorem~6.2.2]{W94}, we have
\[
H^1(\mathbb{Z}/m,A)\cong\frac{\ker \mathcal{N}}{(s-1)A}.
\]
In our case, since $Q=\langle\sigma\rangle
\cong\mathbb{Z}/2$, the norm element acts on $\widehat H$
as $I+\sigma$. Hence
\begin{equation}\label{eq:H1-cyclic}
H^1(Q,\widehat H)\cong
\frac{\ker(I+\sigma)}{\operatorname{Im}(\sigma-I)}.
\end{equation}

By \eqref{induced-action-dual}, for
$\alpha,\beta\in\mathbb{Z}/4$, we have
\begin{align*}
(I+\sigma)(\alpha x+\beta y)
&=\alpha x+\beta y
+\alpha(-x+2y)+\beta(2x+y)\\
&=2\beta x+2(\alpha+\beta)y.
\end{align*}
Since $x,y$ form a basis of $\widehat H$, we obtain
\begin{align*}
(I+\sigma)(\alpha x+\beta y)=0
&\iff 2\beta=2(\alpha+\beta)=0\\
&\iff 2\alpha=2\beta=0\\
&\iff \alpha,\beta\in2(\mathbb{Z}/4).
\end{align*}
Therefore,
\[
\ker(I+\sigma)=\langle 2x,2y\rangle=2\widehat H.
\]

On the other hand, by \eqref{induced-action-dual}, we have
\[
(\sigma-I)(x)=-2x+2y,\qquad
(\sigma-I)(y)=2x.
\]
It follows that
\[
\operatorname{Im}(\sigma-I)
=\langle -2x+2y,2x\rangle
=\langle 2x,2y\rangle
=2\widehat H.
\]
Substituting these into \eqref{eq:H1-cyclic}, we obtain $H^1(Q,\widehat H)=0$ in all four cases.


\begin{thebibliography}{99}

\bibitem{BHPV04}
Wolf P. Barth, Klaus Hulek, Chris A. M. Peters and Antonius Van de Ven.
\emph{Compact complex surfaces}.
Second enlarged edition,
Ergeb. Math. Grenzgeb. (3), vol.~4,
Springer-Verlag, Berlin, 2004.

\bibitem{BCG08}
Ingrid C. Bauer, Fabrizio Catanese and Fritz J. Grunewald.
\emph{The classification of surfaces with $p_g=q=0$ isogenous to a product of curves}.
Pure Appl. Math. Q. \textbf{4} 2008, no.~2, 547--586.

\bibitem{BCP11}
Ingrid Bauer, Fabrizio Catanese and Roberto Pignatelli.
\emph{Surfaces of general type with geometric genus zero: a survey}.
In \emph{Complex and differential geometry},
Springer Proc. Math., vol.~8,
Springer, Heidelberg, 2011, pp.~1--48.

\bibitem{B96}
Arnaud Beauville.
\emph{Complex algebraic surfaces}.
Second edition,
London Math. Soc. Stud. Texts, vol.~34,
Cambridge University Press, Cambridge, 1996.

\bibitem{CCCK25}
Paolo Cascini, Fabrizio Catanese, Yifan Chen and JongHae Keum.
\emph{Mori dream spaces and $\mathbb{Q}$-homology quadrics}.
Pacific J. Math. \textbf{339} (2025), no.~2, 223--242.

\bibitem{C00}
Fabrizio Catanese.
\emph{Fibred surfaces, varieties isogenous to a product and related moduli spaces}.
Amer. J. Math. 122 (2000), no.~1, 1--44.


\bibitem{C08}
Fabrizio Catanese.
\emph{Differentiable and deformation type of algebraic surfaces, real and symplectic structures}.
In \emph{Symplectic 4-manifolds and algebraic surfaces},
Lecture Notes in Math., vol.~1938,
Springer, Berlin, 2008, pp.~55--167.

\bibitem{CF26}
Fabrizio Catanese and Davide Frapporti.
\emph{Cohomologically or numerically trivial automorphisms of surfaces of general type}.
arXiv:2601.18389, 2026.

\bibitem{CKKL26}
Fabrizio Catanese, JongHae Keum, Do Geun Kim and Kyoung-Seog Lee.
\emph{Odd and even fake quadrics isogenous to a product}. arXiv:2611.06077, 2026.

\bibitem{DHW12}
Karel Dekimpe, Manfred Hartl and Sarah Wauters.
\emph{A seven-term exact sequence for the cohomology of a group extension}.
J. Algebra \textbf{369} (2012), 70--95.

\bibitem{D99}
Igor V. Dolgachev.
\emph{Invariant stable bundles over modular curves $X(p)$}.
In \emph{Recent progress in algebra (Taejon/Seoul, 1997)},
Contemp. Math., vol.~224,
American Mathematical Society, Providence, RI, 1999,
pp.~65--99.

\bibitem{D03}
Igor V. Dolgachev.
\emph{Lectures on invariant theory}.
London Math. Soc. Lecture Note Ser., vol.~296,
Cambridge University Press, Cambridge, 2003.

\bibitem{F13}
Davide Frapporti.
\emph{Mixed quasi-\'etale surfaces, new surfaces of general type with $p_g=0$ and their fundamental group}.
Collect. Math. \textbf{64} (2013), no.~3, 293--311.

\bibitem{FL22}
Davide Frapporti and Kyoung-Seog Lee.
\emph{Divisors on surfaces isogenous to a product of mixed type with $p_g=0$}.
Pacific J. Math. \textbf{318} (2022), no.~2, 233--247.

\bibitem{FP15}
Davide Frapporti and Roberto Pignatelli.
\emph{Mixed quasi-\'etale quotients with arbitrary singularities}.
Glasgow Math. J. \textbf{57} (2015), no.~1, 143--165.

\bibitem{FP15App}
Davide Frapporti and Roberto Pignatelli.
\emph{Appendix A: The surfaces}.
Supplementary material to \cite{FP15}, 11 pp.
Available at
\url{https://pignatelli.maths.unitn.it/papers/TablesMixed.pdf},
accessed 4 December 2026.

\bibitem{F82}
Michael H. Freedman.
\emph{The topology of four-dimensional manifolds}.
J. Differential Geom. \textbf{17} (1982), no.~3, 357--453.

\bibitem{H66}
Friedrich Hirzebruch.
\emph{Topological methods in algebraic geometry}.
Third enlarged edition,
Grundlehren Math. Wiss., vol.~131,
Springer-Verlag, Berlin, 1966.

\bibitem{HS53}
Gerhard P. Hochschild and Jean-Pierre Serre.
\emph{Cohomology of group extensions}.
Trans. Amer. Math. Soc. \textbf{74} (1953), no.~1, 110--134.

\bibitem{HL97}
Daniel Huybrechts and Manfred Lehn.
\emph{The geometry of moduli spaces of sheaves}.
Aspects of Mathematics, vol.~E31,
Friedr. Vieweg \& Sohn, Braunschweig, 1997.

\bibitem{K87}
Gregory Karpilovsky.
\emph{The Schur multiplier}.
London Math. Soc. Monogr. (N.S.), vol.~2,
The Clarendon Press, Oxford University Press, New York, 1987.

\bibitem{LMFDB26}
The LMFDB Collaboration.
\emph{The $L$-functions and modular forms database}.
\url{https://www.lmfdb.org}, 2026, [Online; accessed 15 December 2026].

\bibitem{NS65}
Mudumbai Seshachalu Narasimhan and Conjeeveram Srirangachari Seshadri.
\emph{Stable and unitary vector bundles on a compact Riemann surface}.
Ann. of Math. (2) \textbf{82} (1965), no.~3, 540--567.

\bibitem{N26}
Nitin Nitsure.
\emph{The Narasimhan--Seshadri theorem revisited}.
Indian J. Pure Appl. Math. \textbf{57} (2026), no.~1, 175--196.

\bibitem{Sah74}
Chih-Han Sah.
\emph{Cohomology of split group extensions}.
J. Algebra \textbf{29} (1974), 255--302.

\bibitem{S73}
Jean-Pierre Serre.
\emph{A course in arithmetic}.
Grad. Texts in Math., vol.~7,
Springer-Verlag, New York--Heidelberg, 1973.

\bibitem{W94}
Charles A. Weibel.
\emph{An introduction to homological algebra}.
Cambridge Stud. Adv. Math., vol.~38,
Cambridge University Press, Cambridge, 1994.


\end{thebibliography}
\end{document}